\documentclass[svgnames,11pt,letterpaper]{amsart}
\usepackage[letterpaper, margin=1.25in]{geometry}
\usepackage[english]{babel}
\usepackage[usenames,dvipsnames]{xcolor}
\usepackage{enumerate,subcaption,overpic}  
\usepackage{url}
\usepackage{amsmath,amssymb,latexsym,mathrsfs,amssymb,amsthm}
\usepackage{bbding}
\usepackage{pifont}
\usepackage{etaremune}
\usepackage{enumitem}
\usepackage{graphicx}
\usepackage[normalem]{ulem}
\usepackage{amsthm}
\usepackage{setspace}
\newtheorem{theorem}{Theorem}[section]
\newtheorem{lemma}[theorem]{Lemma}
\newtheorem{proposition}[theorem]{Proposition}
\newtheorem{corollary}[theorem]{Corollary}

\newtheorem{remark}[theorem]{Remark}

\theoremstyle{definition}

\newtheorem{rhp}{Riemann-Hilbert Problem}
\newcommand{\rhref}[1]{Riemann-Hilbert Problem~\ref{#1}}

\numberwithin{equation}{section}

\definecolor{NiceBlue}{HTML}{0069d6}
\definecolor{Teal}{rgb}{0.07,0.4,0.4}

\newcommand{\ii}{\ensuremath{\mathrm{i}}}
\newcommand{\ee}{\ensuremath{\mathrm{e}}}
\newcommand{\dd}{\ensuremath{\mathrm{d}}}

\DeclareMathOperator{\tr}{tr}

\let\Im=\undefined\DeclareMathOperator{\Im}{Im}
\newcommand\hs{\mathfrak I_2}
\newcommand\tc{\mathfrak I_1}

\newcommand{\amp}{\beta}
\newcommand{\pa}{A}
\newcommand{\pb}{B}

\usepackage[colorlinks=true,linkcolor=MidnightBlue,citecolor=MidnightBlue, urlcolor=Teal]{hyperref}

\title[Spectral Characterization of Rogue Waves of Infinite Order]
{Spectral Characterization of Rogue Waves of Infinite Order}

\author{Deniz Bilman}
\address{Deniz Bilman:  Department of Mathematical Sciences, University of Cincinnati, Cincinnati, OH, USA}
\email{bilman@uc.edu}
\author{Thierry Laurens}
\address{Thierry Laurens:  Department of Mathematics, University of Michigan, Ann Arbor, MI, USA}
\email{tlaurens@umich.edu}
\author{Peter D.~Miller}
\address{Peter D. Miller:  Department of Mathematics, University of Michigan, Ann Arbor, MI, USA}
\email{millerpd@umich.edu}

\date{\today}
\begin{document}




\begin{abstract}
We study a family of particular solutions of the focusing nonlinear Schr\"odinger equation called general rogue waves of infinite order from the point of view of the spectral theory of the non-selfadjoint Zakharov-Shabat operator.  
These solutions lie in $L^2(\mathbb{R})$, but not in the space $L^1(\mathbb{R})$ in which standard scattering theory based on Jost solutions is formulated.  

We establish that these solutions lie in the Sobolev space $H^s(\mathbb{R})$ for all $s\ge 0$, and we prove that all of the infinitely many Poisson-commuting Hamiltonians of the focusing AKNS hierarchy vanish for these solutions except for the mass (squared $L^2$-norm).  

To investigate the spectral properties of the solutions, we make use of the perturbation determinant, which is well defined for $L^2(\mathbb{R})$ potentials.  
We explicitly calculate this determinant for general rogue waves of infinite order and show that it does not have the form of those appearing in classical scattering theory where they are given by a trace formula; instead its inner/outer factorization consists entirely of a ``singular inner factor'' generated by a Dirac mass at the origin.  
We further establish that this special type of determinant arises universally under $L^2(\mathbb{R})$ convergence of sequences of Schwartz potentials with suitable conditions on their classical scattering data, generalizing several previously known limits leading to infinite-order rogue waves.
\end{abstract}

\maketitle

\section{Introduction}

General rogue waves of infinite order are a family of recently discovered solutions $q=Q(x,t;\mathbf{G}(\pa,\pb),\amp)$ of the focusing nonlinear Schr\"{o}dinger (NLS) equation
\begin{equation}
\ii q_t + \frac{1}{2}q_{xx} + |q|^2 q = 0,\qquad -\infty < x < +\infty,
\label{nls}
\end{equation}
parametrized by a positive real number $\amp>0$ and a $2\times 2$ matrix with unit determinant having the form
\begin{equation}
\mathbf{G}(\pa,\pb) := \frac{1}{\sqrt{|\pa|^2 + |\pb|^2}}\begin{bmatrix} \pa & \pb^* \\ -\pb & \pa^* \end{bmatrix}, \qquad \pa,\pb\in\mathbb{C}, \qquad \pa\cdot\pb \neq 0.
\label{G-mat}
\end{equation}
To our knowledge, the first time a solution in this family appeared in the literature (in the special case $A=B$ real) was in a 2017 paper of Suleimanov \cite{Suleimanov17} conjecturing a dispersive mechanism for the regularization of a collapsing solution of the dispersionless form of the focusing nonlinear Schr\"odinger equation.  This conjecture was later proved and extended to the whole integrable hierarchy of the focusing nonlinear Schr\"odinger equation \eqref{nls} in \cite{BuckinghamJM25}.  The same solution was proved in \cite{BilmanLM2020} to arise as a kind of near-field high-order limit of finite-order fundamental rogue wave solutions of \eqref{nls}, which explains our terminology.  The generalization to include the parameters $A,B$ first appeared in \cite{BilmanB2019}, where a similar high-order limit was taken for soliton solutions which have additional parameters leading to the possibility of $A\neq B$.  Near-field high-order limits of both solitons and rogue waves were put into a unified framework in \cite{BilmanM2024a}, and in \cite{BilmanM2022a} a further generalization showed that the same family of solutions arises in such a limit whenever an infinite sequence of identical Darboux transformations is repeatedly applied starting from an arbitrary ``seed'' solution of \eqref{nls} (the seed is the vacuum for the soliton limit and is the uniform plane wave for the rogue-wave limit).  Very recently, general rogue waves of infinite order have appeared in the theory of soliton gases for the focusing nonlinear Schr\"odinger equation \cite{GkogkouMM26} which shows that the universal nature of their appearance in near-field high-order limits also extends to certain nonlinear superpositions of solitons with random parameters.  Finally, we point out that general infinite-order rogue waves restricted to $t=0$ have also appeared in integrable problems not directly connected with the focusing nonlinear Schr\"odinger equation.  For instance, they describe a certain kind of self-similar boundary-layer phenomenon in general solutions of the sharp-line Maxwell-Bloch system of quantum optics \cite{LiM24}.  They also describe the asymptotic behavior of a sequence of rational solutions $u_n(x;m)$ with complex parameter $m\in\mathbb{C}\setminus (\mathbb{Z}+\frac{1}{2})$ of the Painlev\'e-III equation in the limit $n\to\infty$ with $z=nx$ bounded \cite{BarhoumiLMP24}.  This connection also shows that when $t=0$ the solutions can be represented in terms of the Fredholm determinant of the continuous Bessel kernel (see also \cite[Theorem 1.16]{BilmanM2025}).

\begin{figure}[h]
{\centering
\includegraphics[width=\linewidth]{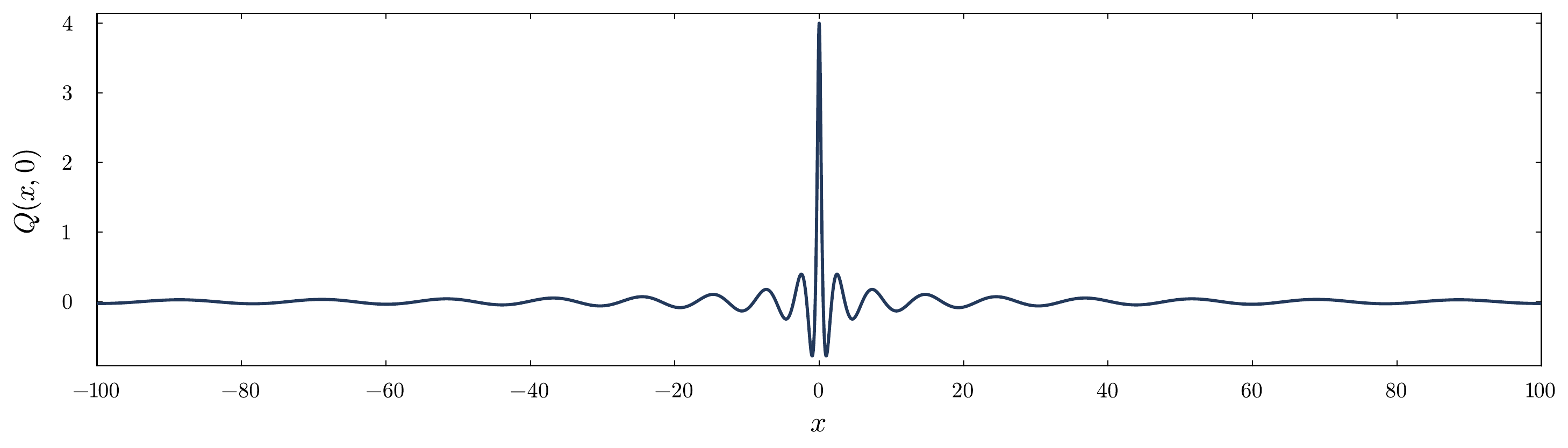}\\
\includegraphics[width=\linewidth]{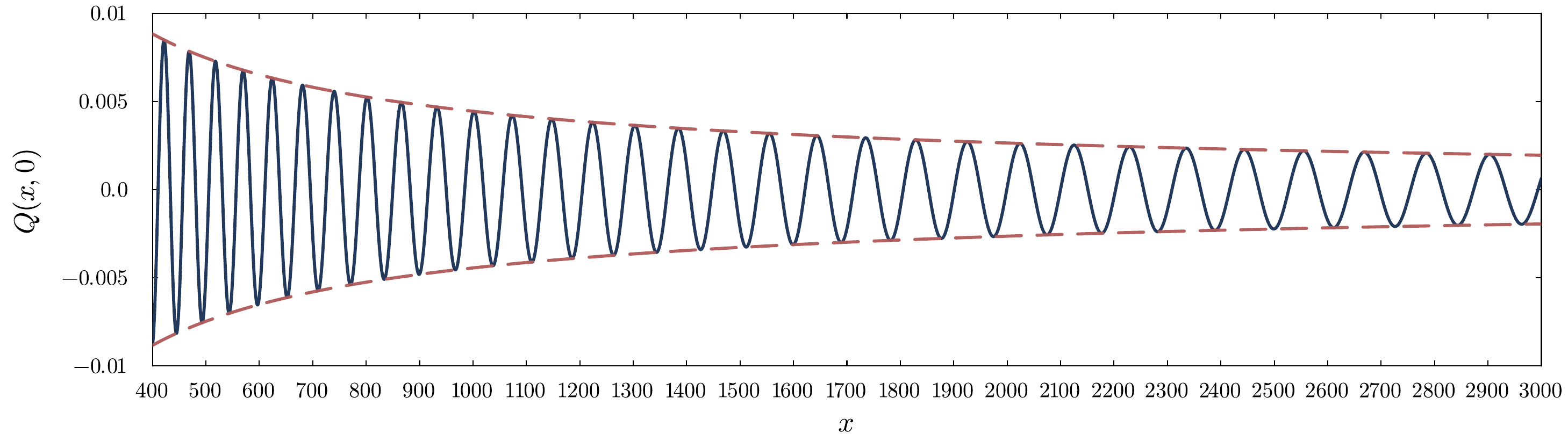}
}
\caption{Top:  $Q(x,0;\mathbf{G}(1,1),1)$ as a function of $x$.  Bottom:  the same function plotted for very large positive $x$, along with upper and lower envelopes $\pm c x^{-\frac{3}{4}}$ with $c:=2^{\frac{5}{4}}\sqrt{\ln(2)/(2\pi)}$ predicted by large-$x$ asymptotics (see \cite[Eqn.\@ (24)]{Suleimanov17} and \cite[Corollary 5]{BilmanLM2020}).}
\label{fig:numerics}
\end{figure}

\begin{figure}[h]
{\centering
\includegraphics[width=\linewidth]{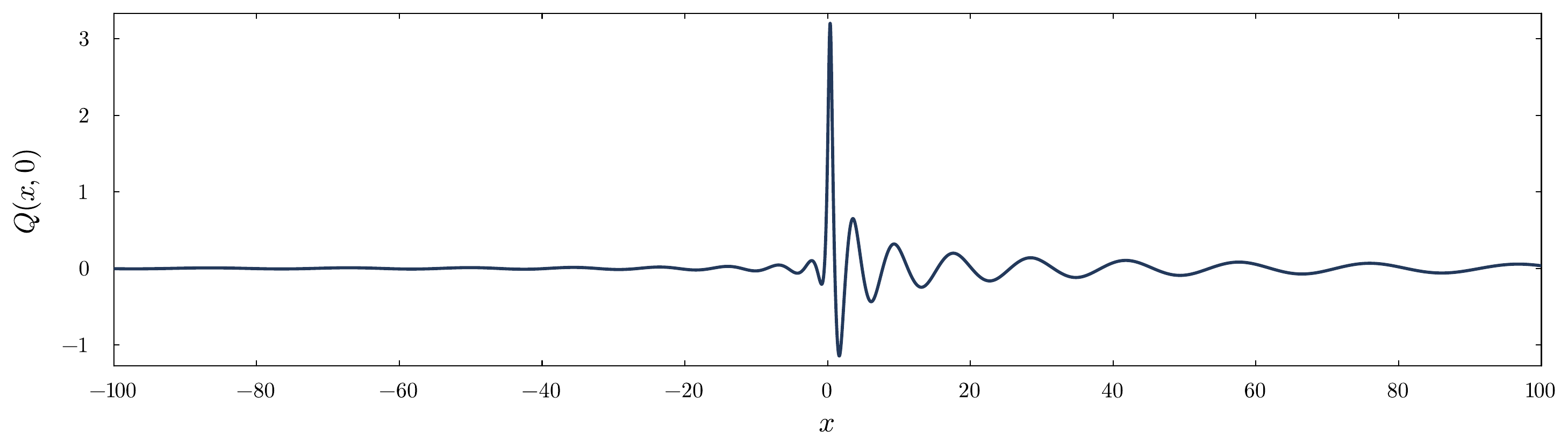}\\
\includegraphics[width=\linewidth]{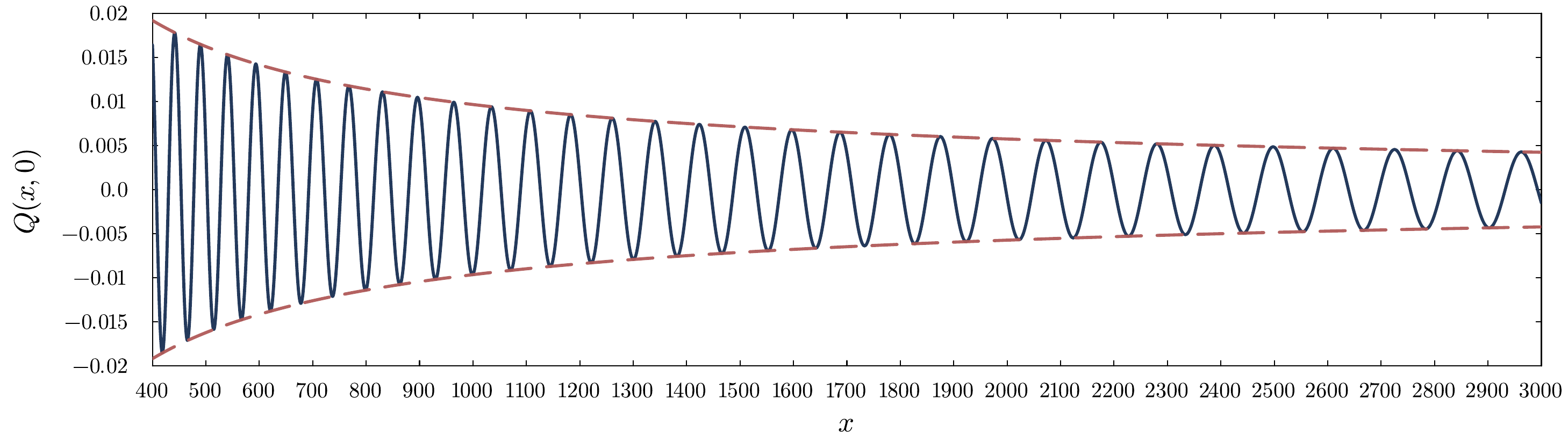}
}
\caption{Top:  $Q(x,0;\mathbf{G}(\cos(\frac{7}{16}\pi),\sin(\frac{7}{16}\pi)),1)$ as a function of $x$.  Bottom:  the same function plotted for very large positive $x$, along with upper and lower envelopes $\pm c x^{-\frac{3}{4}}$ with $c:=2^{\frac{5}{4}}\sqrt{\ln(1+\tan(\frac{7}{16}\pi)^{2})/(2\pi)}$ predicted by large-$x$ asymptotics (the envelopes can be extracted from \cite[Theorem 1.8]{BilmanM2025} with $v=0$ and $\tau = \tan(\frac{7}{16}\pi)$).}
\label{fig:numerics-2}
\end{figure}

General rogue waves of infinite order are by no means explicit solutions of \eqref{nls}; rather they are defined in terms of the solution of a Riemann-Hilbert problem (or, equivalently, a singular integral equation) posed on a Jordan curve in the complex plane; see Riemann-Hilbert Problem \ref{rhp:near-field} below for details. It follows from the analytic Fredholm theory associated with this Riemann-Hilbert problem that $Q(x,t;\mathbf{G}(\pa,\pb),\amp)$ is a global solution of \eqref{nls} that is a real-analytic function of $(x,t)\in\mathbb{R}^2$, also depending real analytically on $\amp$ and the real and imaginary parts of the parameters $\pa$ and $\pb$; see \cite[Proposition 1.1]{BilmanM2025}.  The Riemann-Hilbert problem defining $Q(x,t;\mathbf{G}(\pa,\pb),\amp)$ can also be solved numerically, allowing for the evaluation of the solution by independent calculations for each $(x,t)$ pair.  When carried out using algorithms such as in the \texttt{Julia} package \texttt{RogueWaveInfiniteNLS.jl} \cite{package}, this computation actually becomes better conditioned when the arguments $(x,t)$ are large.  Some representative plots of the solution for $\pa=\pb$ and $\amp=1$ are shown in Figure~\ref{fig:numerics} and for $\pb/\pa = \tan(\frac{7}{16}\pi)$ and $\amp=1$ in Figure~\ref{fig:numerics-2}.

In a series of papers \cite{BilmanLM2020, BilmanM2025}, two of the authors have established the following key properties of general rogue waves of infinite order which are peculiar from the point of view of soliton resolution theory associated with \eqref{nls}. The first property is that $Q(\diamond, t; \mathbf{G}(\pa,\pb),\amp) \in L^2(\mathbb{R})\setminus L^1(\mathbb{R})$ with 
\begin{equation}
\| Q(\diamond, t; \mathbf{G}(\pa,\pb),\amp) \|_{L^2(\mathbb{R})} = \sqrt{8\amp},
\label{M Q intro}
\end{equation}
see \cite[Proposition 8]{BilmanLM2020} for the case $\pa = \pm \pb = 1$ and \cite[Theorem 1.9]{BilmanM2025} for the general case. Although 
the initial-value problem on the line for \eqref{nls} is globally well-posed in $L^2(\mathbb{R})$ \cite{Tsutsumi1987}, the inverse-scattering transform method does not apply to these solutions due to their slow decay rate as $x\to \pm \infty$: $Q(x,t;\mathbf{G}(\pa,\pb),\amp)$ is of size $|x|^{-\frac{3}{4}}$ in this limit \cite[Theorem 1.18]{BilmanM2025} (see also Figure~\ref{fig:numerics}). Put differently, the rogue waves of infinite order are not immediately associated with any sensible scattering data within the standard theory that assumes initial data in $L^1(\mathbb{R})$ (as can be found in \cite{BealsC1984, FaddeevT, ZakharovS1972}).
On the other hand, it is known \cite{BorgheseJM2018} that the long-time development of generic initial data $q_0(x)$ in $H^{1,1}(\mathbb{R})=\{f \in L^2(\mathbb{R})\colon x f, f^{\prime} \in L^2(\mathbb{R})\}\subset L^1(\mathbb{R})$ is given asymptotically by
a sum of finitely many one-soliton solutions or multi-soliton bound states (if any) of \eqref{nls} plus dispersive radiation, which decays in sup-norm proportionally to $t^{-\frac{1}{2}}$ and is written in terms of the reflection coefficient, plus an error term of size $O(t^{-\frac{3}{4}})$. If the initial data bears no solitons, then the solution is of size $O(t^{-\frac{1}{2}})$ as $t \rightarrow +\infty$. Here ``generic'' initial data refers to potentials $q_0 = q(\diamond,0) \in L^1(\mathbb{R})$ that give rise to finitely many simple eigenvalues for the non-self-adjoint Zakharov-Shabat/AKNS problem \cite{AblowitzKNS1974,ZakharovS1972}
\begin{equation}
\mathbf{u}_x(x;\lambda )=
\begin{bmatrix}
-\ii \lambda & q_0(x) \\
-q_0(x)^* & \ii \lambda
\end{bmatrix}
\mathbf{u}(x;\lambda)
\label{ZS}
\end{equation}
and that do not generate any spectral singularities---resonances or point spectra embedded in the continuous spectrum for \eqref{ZS} ($\lambda\in\mathbb{R}$ in this case). Such data indeed forms an open dense subset of $L^1(\mathbb{R})$ \cite{BealsC1984}.

The second property is that, in contrast with this dichotomy, general rogue waves of infinite order exhibit \emph{anomalously slow} temporal decay rate: $Q(\diamond,t; \mathbf{G}(\pa,\pb),\amp)\to 0$ in $L^\infty(\mathbb{R})$ at a rate no faster than $t^{-\frac{1}{3}}$ as $t\to\pm\infty$, see \cite[Theorem 5]{BilmanLM2020} and \cite[Theorem 1.22]{BilmanM2025}.
Thus, these solutions neither generate any coherent structures (solitons) for large time $t$ nor do they exhibit the expected $O(t^{-\frac{1}{2}})$ decay consistent with solitonless initial data in smaller spaces such as $H^{1,1}(\mathbb{R})$.  Note that even other special solutions of \eqref{nls} associated with limits of sequences of multisoliton solutions may \emph{not} exhibit this anomalous decay; indeed this is the case \cite{BilmanGMM26+} for the Painlev\'e-V solutions found in \cite{GkogkouMM26} that themselves degenerate in a certain limit to general rogue waves of infinite order.

What makes general rogue waves of infinite order exhibit such slow temporal decay? Our aim is to investigate whether such behavior can be characterized 
or detected via spectral data associated with \eqref{ZS}, even in absence of any suitable inverse-scattering framework, or via other related invariants.  
%
With this paper, we take a first step in this direction.

\subsection{Main results}
\label{s:results}

From \eqref{M Q intro}, we know that the general rogue waves of infinite order are in $L^2(\mathbb{R})$.  Our first result shows that this remains true even after taking an arbitrary number of spatial derivatives; its proof will be given in Section~\ref{s:proof-main}.
\begin{theorem}[Sobolev regularity]
\label{thm:Sobolev-regularity}
Fix $\amp>0$ and $\pa,\pb\in\mathbb{C}$ with $\pa\cdot\pb\neq 0$ as in \eqref{G-mat}. For each $t\in\mathbb{R}$, we have $Q(\diamond, t; \mathbf{G}(\pa,\pb),\amp)\in H^s(\mathbb{R})$ for all $s\geq 0$.
\end{theorem}

With this regularity in hand, it turns out (see Proposition~\ref{p:conserved} below) that all of the infinitely many conserved quantities of NLS with differential polynomial densities are well defined for the rogue waves of infinite order.  A natural question arises: what are the values of these conserved quantities?  The conserved quantities we have in mind are the infinitely many Hamiltonians associated with the focusing AKNS hierarchy: 
\begin{equation}
\mathcal{H}_{\ell}(q):= \int_{\mathbb{R}} q(x)^* w_{\ell}(x) \, \dd x,\quad \ell\in\mathbb{Z}_{\geq 0},
\label{general-Hamiltonian}
\end{equation}
where $\{w_\ell\}_{\ell=0}^\infty$ is a sequence of differential polynomials in $q,q^*$ generated by the explicit recursion 
\begin{equation}
\begin{aligned}
w_0(x) &= q(x),\\
w_{\ell+1}(x) &= -\ii\partial_x w_{\ell}(x)
- q(x)^* \sum_{k=0}^{\ell-1} w_k(x) w_{\ell-1-k}(x),
\quad \text{for } \ell\in\mathbb{Z}_{\geq 0},\label{w-recursion}
\end{aligned}
\end{equation}
with the convention that the summation is empty for $\ell=0$. The first few $w_\ell$ are given by
\begin{multline}
w_0 = q(x),\quad w_1 = -\ii q_x(x),\quad w_2 = -q_{x x}(x)-|q(x)|^2 q(x),\\
w_3 =  \ii q_{x x x}(x)+\ii \left(4|q(x)|^2 q_x(x)+q(x)^2 q_x(x)^*\right),
\end{multline}
and the associated Hamiltonians are
\begin{alignat}{2}
\text{mass}:&\quad &&\mathcal{H}_0(q) = \int_{\mathbb{R}} |q(x)|^2  \, \dd x = \| q\|_{L^2(\mathbb{R})}^2,\label{H0}\\
\text{momentum}:&\quad && \mathcal{H}_1(q) = \frac{1}{\ii} \int_{\mathbb{R}} q(x)^* q_x(x) \, \dd x,\\
\text{NLS Hamiltonian}:&\quad && \mathcal{H}_2(q) = \int_{\mathbb{R}}\left( |q_x(x)|^2 - |q(x)|^4 \right)\, \dd x,\\
\text{mKdV Hamiltonian}:&\quad && \mathcal{H}_3(q) =\frac{1}{\ii} \int_{\mathbb{R}} \left(q_x(x)^* q_{xx}(x) + 3 |q(x)|^2 q(x)q_x(x)^* \right)\, \dd x,
\end{alignat}
and so on.
The rescaled Hamiltonians $\widetilde{\mathcal{H}}_\ell(q) := (-1)^\ell 2^{1-\ell} \mathcal{H}_{\ell}(q)$ for $\ell\in\mathbb{Z}_{\geq 0}$ generate the focusing (complex) AKNS hierarchy of commuting flows:
\begin{alignat}{3}
&\ell = 0\colon &&\quad \ii q_{t_0} -2 q =0 &&\qquad \text{(phase rotation),}\label{phase-rot}\\
&\ell = 1\colon &&\quad q_{t_1} -  q_x=0&&\qquad \text{(transport equation),}\\
&\ell = 2\colon &&\quad\ii  q_{t_2}+ \frac{1}{2}  q_{xx} + | q|^2  q =0&&\qquad \text{(focusing NLS equation),}\label{nls-x}\\
&\ell = 3\colon &&\quad  q_{t_3} + \frac{1}{4}  q_{xxx} + \frac{3}{2} | q|^2  q_x =0&&\qquad \text{(focusing mKdV equation),}\label{mkdv}
\end{alignat}
and so on, via the Hamiltonian structure
\begin{equation}
\ii q_{t_\ell} = \frac{\delta \widetilde{\mathcal{H}}_\ell}{\delta q^*} ,
\quad\text{where}\quad
\frac{\dd}{\dd s} \widetilde{\mathcal{H}}_\ell(q+sf) \bigg|_{s=0} = \int \frac{\delta \widetilde{\mathcal{H}}_\ell}{\delta q}f + \frac{\delta \widetilde{\mathcal{H}}_\ell}{\delta q^*} f^*\, \dd x .
\end{equation}

For functions $q$ in the Schwartz class $\mathcal{S}(\mathbb{R})$, repeated integration by parts allows one to rewrite the density $q^* w_{\ell}$ as a finite sum of differential monomials in $q$ and $q^*$ whose associated total integrals are continuous functionals on $H^{\ell / 2}(\mathbb{R})$ by H\"{o}lder's inequality and the one-dimensional Sobolev embeddings; see Proposition~\ref{p:conserved}. Since $\mathcal{S}(\mathbb{R})$ is dense in $H^{\ell / 2}(\mathbb{R})$, $q\mapsto \mathcal{H}_{\ell}(q)$ extends (uniquely) as a continuous functional on $H^{\ell / 2}(\mathbb{R})$. As the general rogue waves of infinite order are in $H^s(\mathbb{R})$ for any $s$ by Theorem~\ref{thm:Sobolev-regularity},  these conserved quantities are well-defined at each point in time.

As mentioned in \eqref{M Q intro}, the general rogue waves of infinite order satisfy
\begin{equation}
\mathcal{H}_{0}(Q(\diamond, t;\mathbf{G}(\pa,\pb), \amp)) = 8\amp.
\end{equation}
A second main result of our paper is the following theorem, which is also proved in Section~\ref{s:proof-main}.

\begin{theorem}[Conserved quantities]\label{thm:conserved}
Fix $\amp>0$ and $\pa,\pb\in\mathbb{C}$ with $\pa \cdot \pb \neq 0$. For each $t\in\mathbb{R}$, the profile $Q(\diamond,t;\mathbf{G}(\pa,\pb),\amp)$ of the general rogue wave of infinite order satisfies
\begin{equation}
\mathcal{H}_{\ell}(Q(\diamond,t;\mathbf{G}(\pa,\pb),\amp)) \equiv 0\quad\text{for all}~\ell\geq 1.
\label{Hl Q}
\end{equation}
\end{theorem}

Relabeling the potential as $q_0=q$, the Zakharov-Shabat/AKNS problem \eqref{ZS} can be recast as
\begin{equation}
\mathscr{L}(q) \mathbf{u}(x;\lambda)  = \lambda \mathbf{u}(x;\lambda) ,
\label{Lax-x}
\end{equation}
where $\mathscr{L}(q)$ is the matrix-valued Lax operator 
\begin{equation}
\mathscr{L}(q):= \begin{bmatrix} \ii\partial_x & -\ii q(x) \\ -\ii q(x)^* & -\ii\partial_x \end{bmatrix}.
\label{L-op}
\end{equation}
For Schwartz-class functions $q$, one constructs for $\lambda$ in the closed upper half-plane $\overline{\mathbb{C}_+}$ two Jost solutions $\mathbf{u}(x; \lambda) =  \boldsymbol{\phi}_1^-(x; \lambda), \boldsymbol{\phi}_2^+(x; \lambda)$ of \eqref{Lax-x} that are uniquely determined by their asymptotic behavior for large $x\in\mathbb{R}$:
\begin{equation}
\lim_{x\to-\infty}\ee^{\ii\lambda x}\boldsymbol{\phi}_1^-(x;\lambda)=\begin{bmatrix}1\\0\end{bmatrix},
\quad
\lim_{x\to+\infty}\ee^{-\ii\lambda x}\boldsymbol{\phi}_2^+(x; \lambda)=\begin{bmatrix}0\\1\end{bmatrix}.\label{jost}
\end{equation}
Similarly, one constructs for $\lambda\in\overline{\mathbb{C}_-}$ two Jost solutions $\mathbf{u}(x; \lambda) = \boldsymbol{\phi}_1^+(x; \lambda), \boldsymbol{\phi}_2^-(x; \lambda)$ of \eqref{Lax-x} that are uniquely determined by their asymptotic behavior for large $x\in\mathbb{R}$:
\begin{equation}
\lim_{x\to+\infty}\ee^{\ii\lambda x}\boldsymbol{\phi}_1^+(x;\lambda)=\begin{bmatrix}1\\0\end{bmatrix},
\quad
\lim_{x\to-\infty}\ee^{-\ii\lambda x}\boldsymbol{\phi}_2^-(x; \lambda)=\begin{bmatrix}0\\1\end{bmatrix}.
\label{scat-relation}
\end{equation}
\begin{remark}
For some $q$, possibly not even Schwartz, the conditions \eqref{jost} may define Jost solutions that admit analytic continuation in $\lambda$ to a domain larger than $\overline{\mathbb{C}_+}$.  Similarly, the conditions \eqref{scat-relation} may define Jost solutions that admit continuation to a domain larger than $\overline{\mathbb{C}_-}$.  For instance if $q$ has compact support, then all four Jost solutions can be continued to $\lambda\in\mathbb{C}$ as entire functions.
 Note however, that these continuations are in general no longer uniquely determined by the given normalization conditions. 
\end{remark}
Then the \emph{scattering matrix} $\mathbf{S}(\lambda;q)$ is defined for $\lambda\in\mathbb{R}$ through the scattering relation 
\begin{equation}
\begin{bmatrix} \boldsymbol{\phi}_1^-(x; \lambda); & \boldsymbol{\phi}_2^-(x; \lambda) \end{bmatrix}
=
\begin{bmatrix} \boldsymbol{\phi}_1^+(x; \lambda); & \boldsymbol{\phi}_2^+(x; \lambda) \end{bmatrix}
\mathbf{S}(\lambda;q),
\label{scat-rel}
\end{equation}
and has the form
\begin{equation}
\mathbf{S}(\lambda;q) := 
\begin{bmatrix}a(\lambda;q) & -b(\lambda;q)^*\\b(\lambda;q) & a(\lambda;q)^*\end{bmatrix}.
\label{scat-mat}
\end{equation}
Indeed, by Abel's Theorem, the Wronskians
\begin{align}
a(\lambda;q)&:=\det\!\left(\boldsymbol{\phi}_1^-(x;\lambda);\boldsymbol{\phi}_2^+(x;\lambda)\right),\label{a-def}\\
b(\lambda;q)&:=\det\!\left(\boldsymbol{\phi}_1^+(x;\lambda);\boldsymbol{\phi}_1^-(x;\lambda)\right) \label{b-def}
\end{align}
are independent of $x$. The Wronskian \eqref{a-def} defines for $\lambda\in\overline{\mathbb{C}_+}$ the reciprocal of the \emph{transmission coefficient} associated with the potential $q$ for the scattering problem for \eqref{Lax-x}.  $a(\lambda;q)$ is an analytic function of $\lambda\in\mathbb{C}_+$ and is continuous for $\lambda\in\overline{\mathbb{C}_+}$. Clearly, if $a(\lambda;q)=0$ for some $\lambda\in\mathbb{C}$, then $\boldsymbol{\phi}_1^-(\diamond;\lambda)$ and $\boldsymbol{\phi}_2^+(\diamond;\lambda)$ are proportional and they are both $L^2$-eigenfunctions of $\mathscr{L}(q)$. The Wronskian \eqref{b-def} is defined for $\lambda\in \mathbb{R}$ and $b(\lambda;q)$ is a Schwartz-class function of $\lambda\in\mathbb{R}$ (for Schwartz-class $q$). The ratio $R(\lambda;q):=b(\lambda;q)/a(\lambda;q)$ defines the \emph{reflection coefficient} associated with the potential $q$ for the scattering problem for \eqref{Lax-x}.  Finally, we note that Abel's Theorem also implies that $\det(\mathbf{S}(\lambda;q))=1$ holds as an identity for $\lambda\in\mathbb{R}$, or equivalently, $|a(\lambda;q)|^2+|b(\lambda;q)|^2=1$.

\begin{remark}
In the discussion above, the potential $q = q(x)$ depends only on the spatial variable.  More generally, if $q(x,t)$ is a function of space and time (such as a solution to \eqref{nls}), then there is a potential $q(\diamond,t)$ associated to each time $t$ and so too scattering data.  In view of this, we will often write $\mathbf{S}(\lambda;t) = \mathbf{S}(\lambda;q(\diamond,t))$ when discussing a fixed solution, and similarly for $a$, $b$, and the Jost solutions. 

In particular, if $q(x,t)$ is a solution to the $\ell$th equation of the AKNS hierarchy \eqref{phase-rot}--\eqref{mkdv}, then the scattering data evolves according to
\begin{equation}
a(\lambda;t) = a(\lambda;0)
\quad\text{and}\quad
b(\lambda;t)=\ee^{2\ii\lambda^\ell t} b(\lambda;0) . 
\label{a b flow}
\end{equation}
\end{remark}

For our next result, we present a context in which the rogue waves of infinite order arise, first introduced in \cite{BilmanB2019} and then revisited in \cite{BilmanM2024a} in greater generality. For $n\in\mathbb{Z}_{\geq 1}$, we let $q_n(x,t;\mathbf{G}(\pa,\pb),1)$ denote the $n^{\mathrm{th}}$-order multisoliton solution of \eqref{nls} from \cite[Riemann--Hilbert problem 2 and (19)]{BilmanM2024a}, where their index $M$ corresponds to $n/2$. This function $q_n(x,t;\mathbf{G}(\pa,\pb),1)$ is an exact solution of \eqref{nls-x} with an identically vanishing reflection coefficient and
\begin{equation}
a(\lambda;q_n(\diamond,t;\mathbf{G}(\pa,\pb),1)) = \left(\frac{\lambda-\ii}{\lambda+\ii}\right)^n ,
\end{equation}
which means that the Zakharov-Shabat/AKNS operator \eqref{L-op} with $q=q_n$ has exactly one complex-conjugate pair of $L^2$-eigenvalues at $\lambda = \pm\ii$ with algebraic multiplicity $n$. The matrix $\mathbf{G}(A,B)$ encodes information about the Jordan chains for these eigenvalues, which have unit geometric multiplicity.

To match our general rogue waves of infinite order, we define
\begin{equation}
q_n(x,t;\mathbf{G}(\pa,\pb),\amp) := \amp q_n(\amp x,\amp^2t;\mathbf{G}(\pa,\pb),1)
\quad\text{for }\amp>0 .
\label{qk-def}
\end{equation}
The general rogue waves of infinite order share this simple dependence on the parameter $\amp$ \cite[Proposition 1.2]{BilmanM2025}.  This rescaling corresponds to a symmetry of \eqref{nls}, namely: if $q(x,t)$ solves \eqref{nls} then so too does
\begin{equation}
(S_\mu q)(x,t) := \mu q(\mu x, \mu^2 t)
\label{nls-scale}
\end{equation}
for any $\mu >0$. At the level of the scattering data, this yields an induced action on the  Wronskian $a$:
\begin{equation}
(\widetilde{S}_\mu a) (\lambda;q(\diamond,t)) := a(\lambda; (S_\mu q)(\diamond,t)) = a(\mu^{-1}\lambda;q(\diamond,t)) .
\label{S-tilde}
\end{equation}
Indeed, from the eigenvalue equation \eqref{Lax-x} we see that the Jost solutions associated to $(S_\mu q)(\diamond,t)$ are
\begin{equation}
\boldsymbol{\phi}_2^+(\mu^{-1}x;\mu^{-1}\lambda) \quad\text{and}\quad \boldsymbol{\phi}_1^-(\mu^{-1}x;\mu^{-1}\lambda) ,
\end{equation}
where $\boldsymbol{\phi}_2^+$ and $\boldsymbol{\phi}_1^-$ denote the Jost solutions \eqref{jost} corresponding to $q(\diamond, \mu^2t)$.
The Wronskian \eqref{a-def} of these solutions then yields \eqref{S-tilde}, after recalling the time-independence of $a$ (see \eqref{a b flow}).  In particular, for the rescaled multisolitons \eqref{qk-def} we have
\begin{equation}
a(\lambda;q_n(\diamond,t;\mathbf{G}(\pa,\pb),\amp)) 
= (\widetilde{S}_\beta a)(\lambda;q_n(\diamond,t;\mathbf{G}(\pa,\pb),1)) 
= \left(\frac{\lambda-\ii\amp}{\lambda+\ii\amp}\right)^n ,
\label{a-qk}
\end{equation}
and so the operator \eqref{L-op} now has eigenvalues at $\lambda = \pm\ii\amp$.

One of the results proven in \cite{BilmanB2019} and \cite{BilmanM2024a} is the following theorem for the rescaled multisoliton solutions
\begin{equation}
Q_n(x,t;\mathbf{G}(\pa,\pb),\amp):=  S_{\frac{2}{n}} q_{n}(x, t;\mathbf{G}(\pa,\pb),\amp) = \frac{2}{n} q_{n}\left( \frac{2}{n} x, \frac{4}{n^2} t;\mathbf{G}(\pa,\pb),\amp \right). 
\label{rescaled-qk}
\end{equation}
\begin{theorem}[Near-field limit, \cite{BilmanB2019, BilmanM2024a}]\label{thm:near-field}
Fix $\amp>0$ and $\pa,\pb\in\mathbb{C}$ with $\pa \cdot \pb \neq 0$. 
We have
\begin{equation}
\lim_{n \rightarrow +\infty} Q_n(x,t;\mathbf{G}(\pa,\pb),\amp)
=Q(x, t;\mathbf{G}(\pa,\pb),\amp) 
\label{Qk conv ptwise}
\end{equation}
uniformly on compact sets in the $(x,t)$-plane.
\end{theorem}

The results of \cite{BilmanB2019, BilmanM2024a} address the case $\amp =1$, and the general case then follows immediately from the rescaling \eqref{qk-def}.
Our next result, also proved in Section~\ref{s:proof-main}, extends the convergence in Theorem~\ref{thm:near-field} to more useful topologies.
\begin{proposition}[Sobolev convergence]
\label{thm:Sobolev-convergence}
Fix $\amp>0$ and $\pa,\pb\in\mathbb{C}$ with $\pa\cdot\pb\neq 0$. For each $t\in\mathbb{R}$ and all $s\ge 0$, we have 
\begin{equation}
\lim_{n\to \infty} \| Q_n(\diamond, t; \mathbf{G}(\pa,\pb),\amp) - Q(\diamond, t; \mathbf{G}(\pa,\pb),\amp) \|_{H^s(\mathbb{R})} = 0.
\label{Qk conv Hs}
\end{equation}
\end{proposition}

An alternative perspective for the reciprocal of the transmission coefficient for a potential $q$, i.e., the Wronskian $a(\lambda;q)$ defined by \eqref{a-def}, is to consider for $\lambda\in\mathbb{C}_+$ the determinant
\begin{equation}
\mathfrak{a}(\lambda;q) := \det(\mathrm{id}+\mathscr{K}\mathscr{M}),
\label{a det}
\end{equation}
where $\mathscr{K}$ and $\mathscr{M}$ are the operators defined by 
\begin{equation}
\begin{aligned}
(\mathscr{K}f)(x)&=[\mathscr{K}(\lambda;q)f](x) := \left(-\ii\lambda-\partial_x\right)^{-\frac{1}{2}} \big[ q(x) \left(-\ii\lambda+\partial_x\right)^{-\frac{1}{2}} f(x) \big] ,\\
(\mathscr{M}f)(x) &=[\mathscr{M}(\lambda;q)f](x) := - \left(-\ii\lambda + \partial_x\right)^{-\frac{1}{2}} \big[ q(x)^* \left(-\ii\lambda-\partial_x\right)^{-\frac{1}{2}} f(x) \big] ,
\end{aligned}
\label{a det 2}
\end{equation}
and $\mathrm{id}$ is the identity operator.
The determinant in \eqref{a det} is in the sense of operators on the Hilbert space $L^2(\mathbb{R})$, as we will expound in Section~\ref{s:pert}.  This does not introduce any ambiguity with the determinant of a matrix (e.g.\ as in \eqref{a-def}), as this operator determinant will only ever be applied to operators on $L^2(\mathbb{R})$.
We define the operators $(-\ii\lambda \pm \partial_x)^{-\frac{1}{2}} $ in \eqref{a det 2} through the Fourier multiplier $(-\ii\lambda \pm \ii \xi  )^{-\frac{1}{2}}$ (with signs correlated), where we take the principal branch of the power function.
Note that if $\lambda$ is in the upper half-plane, then $-\ii\lambda$ and $-\ii\lambda \pm \ii \xi $ lie in the right half-plane, and $\xi\mapsto (-\ii\lambda \pm \ii \xi  )^{-\frac{1}{2}}$ is a bounded function of $\xi\in\mathbb{R}$.

Formally, $\mathfrak{a}(\lambda;q)$ is a rearrangement of
\begin{equation}
\det\!\left([\mathscr{L}(0)-\lambda]^{-1} [\mathscr{L}(q)-\lambda]\right)
\end{equation}
that is well-defined for $q\in L^2(\mathbb{R})$. In view of this representation, $\mathfrak{a}(\lambda;q)$ is sometimes called the \emph{perturbation determinant}. 
Through this lens, Killip, Vi\c{s}an, and Zhang \cite{KillipVZ2018} proved that for $\lambda$ on the positive imaginary axis and far from the origin, the functional $q\mapsto \mathfrak{a}(\lambda;q)$ extends continuously from Schwartz class $\mathcal{S}(\mathbb{R})$ to $H^s(\mathbb{R})$ for any $s>-\frac{1}{2}$. 
More recently, the perturbation determinant was used in \cite{HarropGKV2024} to prove sharp well-posedness of \eqref{nls-x} and \eqref{mkdv} in the scope of $H^s$ spaces. When $\lambda = \ii\kappa$ with $\kappa>0$, then $\log( \mathfrak{a}(\ii\kappa;q))$ coincides with $A(\kappa)$ from \cite{HarropGKV2024}.

In the present work, we contribute the following.
\begin{proposition}[The perturbation determinant]\label{thm:a}
If $q\in L^2(\mathbb{R})$, then:
\begin{enumerate}[label=(\roman*)]
\item The perturbation determinant $\mathfrak{a}(\lambda;q)$ in \eqref{a det} is well defined for $\Im(\lambda)>0$.  
\item The Jost solutions $\boldsymbol{\phi}_2^+(x;\lambda)$ and $\boldsymbol{\phi}_1^-(x;\lambda)$ (see \eqref{jost}) are well defined for each $x\in \mathbb{R}$ and $\Im(\lambda) > \frac12 \|q\|_{L^2(\mathbb{R})}^2$, and their Wronskian $a(\lambda;q)$ (see \eqref{a-def}) agrees with $\mathfrak{a}(\lambda;q)$.
\end{enumerate}
Moreover, if $q$ is Schwartz, then the Jost solutions and Wronskian $a(\lambda;q)$ are defined for all $\Im(\lambda)>0$ and $\mathfrak{a}(\lambda;q)=a(\lambda;q)$ for $\Im(\lambda)>0$.
\end{proposition}

Proposition~\ref{thm:a} is the culmination of various steps in our work: (i) is contained in Proposition~\ref{p:pert-analytic}, (ii) in Proposition~\ref{p:jost} and Corollary~\ref{p:pert-to-wron}, and the final claim will be proved in Proposition~\ref{p:pert-to-a}.

In particular, due to \eqref{M Q intro}, $\mathfrak{a}(\lambda;q)$ is well-defined when $q=Q(\diamond,t;\mathbf{G}(\pa,\pb),\amp)$ is taken to be a general rogue wave of infinite order.  Our next result computes its value.

\begin{theorem}[The perturbation determinant for rogue waves of infinite order]\label{thm:a Q}
Fix $\amp>0$ and $\pa,\pb\in\mathbb{C}$ with $\pa \cdot \pb \neq 0$. For each $t\in\mathbb{R}$, the perturbation determinant for the rogue wave of infinite order $Q(\diamond,t; \mathbf{G}(\pa,\pb),\amp)$ is given by
\begin{equation}
\mathfrak{a}(\lambda;Q) = \ee^{-4\ii \amp \lambda^{-1}} \quad\text{for $\Im(\lambda)>0$}.
\label{a Q}
\end{equation}
\end{theorem}

As we will explain below, this result is in fact a corollary of a more general result (see Theorem~\ref{thm:a Q 2}).
Next, we consider the existence of Jost solutions for general rogue waves of infinite order.

\begin{theorem}[Jost solutions for rogue waves of infinite order]
Let $t\in\mathbb{R}$ be fixed.  Under the same conditions and for the same potential $Q$ as in Theorem~\ref{thm:a Q}, the following statements hold.
\begin{enumerate}[label=(\roman*)]
\item \label{it:RWIO-Jost-i}The Jost solutions $\boldsymbol{\phi}_1^-(x;\lambda)$ and $\boldsymbol{\phi}_2^+(x;\lambda)$ of \eqref{Lax-x} are uniquely determined for all $x\in\mathbb{R}$ and $\lambda\neq 0$ with $\mathrm{Im}(\lambda)\ge 0$ by the normalization conditions \eqref{jost}.  In fact, defining two positive constants by
\begin{equation}
p:=\frac{1}{2\pi}\ln\left(1+\left|\frac{B}{A}\right|^2\right)\quad\text{and}\quad \bar{p}:=\frac{1}{2\pi}\ln\left(1+\left|\frac{A}{B}\right|^2\right),
\label{eq:p-pbar}
\end{equation}
the following refined versions of the normalization conditions in \eqref{jost} hold
\begin{equation}
\ee^{\ii\lambda x}\boldsymbol{\phi}_1^-(x;\lambda)=\begin{bmatrix}\displaystyle 1 -\frac{2\sqrt{2\amp}\,\ii\bar{p}}{\lambda |x|^\frac{1}{2}}+O(|x|^{-\frac{3}{4}})\\ O(|x|^{-\frac{3}{4}})\end{bmatrix},\quad x\to -\infty, 
\label{eq:refined-Jost-minus-1}
\end{equation}
and
\begin{equation}
\ee^{-\ii\lambda x}\boldsymbol{\phi}_2^+(x;\lambda)=\begin{bmatrix}O(x^{-\frac{3}{4}})\\\displaystyle 1-\frac{2\sqrt{2\amp}\,\ii p}{\lambda x^\frac{1}{2}} + O(x^{-\frac{3}{4}})\end{bmatrix},\quad x\to +\infty.
\label{eq:refined-Jost-plus-2}
\end{equation}
Similarly, the Jost solutions $\boldsymbol{\phi}_1^+(x;\lambda)$ and $\boldsymbol{\phi}_2^-(x;\lambda)$ of \eqref{Lax-x} are uniquely determined for all $x\in\mathbb{R}$ and $\lambda\neq 0$ with $\mathrm{Im}(\lambda)\le 0$ by the normalization conditions \eqref{scat-relation}, for which we have the following refined versions:
\begin{equation}
\ee^{\ii\lambda x}\boldsymbol{\phi}_1^+(x;\lambda)=\begin{bmatrix}\displaystyle 1+\frac{2\sqrt{2\amp}\,\ii p}{\lambda x^\frac{1}{2}} +O(x^{-\frac{3}{4}})\\ O(x^{-\frac{3}{4}})\end{bmatrix},\quad x\to +\infty,
\label{eq:refined-Jost-plus-1}
\end{equation}
and
\begin{equation}
\ee^{-\ii\lambda x}\boldsymbol{\phi}_2^-(x;\lambda)=\begin{bmatrix}O(|x|^{-\frac{3}{4}})\\\displaystyle 1+\frac{2\sqrt{2\amp}\,\ii\bar{p}}{\lambda |x|^\frac{1}{2}} + O(|x|^{-\frac{3}{4}})\end{bmatrix},\quad x\to -\infty.
\label{eq:refined-Jost-minus-2}
\end{equation}    
\item \label{it:RWIO-Jost-ii}
All four Jost solutions admit analytic continuation to the maximal domain $\lambda\in\mathbb{C}\setminus\{0\}$ on which they are related explicitly by \eqref{scat-rel} with $\mathbf{S}(\lambda;Q) = \ee^{-4\ii\amp\lambda^{-1}\sigma_3}$.
\item \label{it:RWIO-Jost-iii}
When $\mathrm{Im}(\lambda)>0$, the Wronskian $a(\lambda;Q)$ of $\boldsymbol{\phi}_1^-(x;\lambda)$ and $\boldsymbol{\phi}_2^+(x;\lambda)$ defined in \eqref{a-def} coincides with the perturbation determinant
$\mathfrak{a}(\lambda;Q)$ given in Theorem~\ref{thm:a Q}.  
\end{enumerate}
\label{thm:RWIO-Jost}
\end{theorem}

Theorem~\ref{thm:RWIO-Jost} is proved in Section~\ref{s:RWIO-Jost}, in which explicit formul\ae\ for the Jost solutions will be given in terms of the solution of the Riemann-Hilbert problem underpinning the definition of $Q$.  In particular, \ref{it:RWIO-Jost-ii} shows that even though $Q$ is not of the Schwartz class (or even in the space $L^1(\mathbb{R})$ that is natural for scattering theory), still it admits all four Jost solutions defined in the classical sense and a corresponding scattering matrix $\mathbf{S}(\lambda;Q)$, provided that the single point $\lambda=0$ is omitted from its usual domain $\lambda\in\mathbb{R}$.  The scattering matrix here is diagonal, composed of Wronskians $a(\lambda;Q)=\ee^{-4\ii\amp\lambda^{-1}}$ and $b(\lambda;Q)=0$.  That the Jost solutions exist in the open upper/lower half-planes implies that the Beals-Coifman \cite{BealsC1984} solution matrix 
\begin{equation}\label{M-def}
\mathbf{M}(\lambda;x,t):= \begin{cases}
\begin{bmatrix} \dfrac{1}{a(\lambda;Q)} \boldsymbol{\phi}^-_1(x;\lambda); & \boldsymbol{\phi}^+_2(x;\lambda) \end{bmatrix}\ee^{\ii \lambda x\sigma_3},&\quad \Im(\lambda)>0,\\[1em]
\begin{bmatrix}  \boldsymbol{\phi}^+_1(x;\lambda); &  \dfrac{1}{a(\lambda^*;Q)^*} \boldsymbol{\phi}^-_2(x;\lambda) \end{bmatrix}\ee^{\ii \lambda x\sigma_3},&\quad \Im(\lambda)<0 ,
\end{cases}
\end{equation}
is well-defined and analytic for $\lambda\in\mathbb{C}\setminus\mathbb{R}$, and ought to provide the solution to the associated Riemann-Hilbert problem of inverse-scattering theory (by analogy with the situation for rapidly decaying potentials).  The diagonal scattering relation \eqref{scat-rel} with $\mathbf{S}(\lambda;Q) = \ee^{-4\ii\amp\lambda^{-1}\sigma_3}$ shows that in this case $\mathbf{M}(\lambda;x,t)$ admits unique analytic continuation to the domain $\lambda\in\mathbb{C}\setminus\{0\}$.  The proof of Theorem~\ref{thm:RWIO-Jost} in Section~\ref{s:RWIO-Jost} below then shows that $\mathbf{M}(\lambda;x,t)$ indeed coincides with the solution $\lambda\mapsto \mathbf{P}(\lambda;x,t,\mathbf{G}(\pa,\pb),\amp)$ of Riemann-Hilbert Problem~\ref{rhp:near-field} defining the general rogue wave $Q$ of infinite order, provided that $|\lambda|>\rho$, where $\rho>0$ is the radius of the circular jump contour centered at the origin for that problem.  However, the analytic continuation of the solution through this jump contour provided by \eqref{M-def} evidently has a rather severe singularity at the origin $\lambda=0$.  

\rhref{rhp:near-field} can be solved explicitly at $(x,t)=(0,0)$, and by adapting  \cite[Equation 1.17]{BilmanM2025} to include arbitrary $\amp>0$ via scaling, the solution is
\begin{equation}
\mathbf{P}(\lambda; 0 , 0, \mathbf{G}(\pa,\pb),\amp ) = \begin{cases}  
\mathbf{G}(\pa,\pb)^{-1}, &\quad |\lambda|<\rho ,\\
\mathbf{G}(\pa,\pb)^{-1} \ee^{-2\ii \amp\lambda^{-1}\sigma_3}\mathbf{G}(\pa,\pb)\ee^{2\ii \amp\lambda^{-1}\sigma_3}, &\quad |\lambda|>\rho.
 \end{cases}
 \label{P-explicit-origin}
\end{equation}
Now consider the matrix solution $\mathbf{\Phi}(\lambda;x,t,\mathbf{G}(\pa,\pb),\amp)$ of the initial-value problem for the system of Lax pair equations associated with the potential $Q(x,t;\mathbf{G}(\pa,\pb),\amp)$ subject to the initial condition
\begin{equation}
\mathbf{\Phi}(\lambda;0,0,\mathbf{G}(\pa,\pb),\amp) = \mathbb{I}.
\end{equation}
It follows from Picard iteration that $\mathbf{\Phi}(\lambda;x,t,\mathbf{G}(\pa,\pb),\amp)$ defines an entire function of $\lambda$ for each $(x,t)\in\mathbb{R}^2$. Since the dressing calculation alluded to in the proof of Theorem~\ref{thm:RWIO-Jost} below implies that
\begin{equation}
\mathbf{U}(\lambda;x,t,\mathbf{G}(\pa,\pb),\amp) := \mathbf{P}(\lambda;x,t,\mathbf{G}(\pa,\pb),\amp) \ee^{-\ii (\lambda x + \lambda^2 t)\sigma_3}
\end{equation}
also defines for $|\lambda|\neq \rho$ a fundamental simultaneous solution matrix for the same system of Lax pair equations, a simple uniqueness argument together with \eqref{P-explicit-origin} shows that
\begin{equation}
 \mathbf{U}(\lambda;x,t,\mathbf{G}(\pa,\pb),\amp) = \mathbf{\Phi}(\lambda;x,t,\mathbf{G}(\pa,\pb),\amp) \mathbf{G}(\pa,\pb)^{-1},\quad \text{for $|\lambda|<\rho$}.
\end{equation}
Thus, we find
\begin{equation}
\mathbf{P}(\lambda;x,t, \mathbf{G}(\pa,\pb),\amp) =  \mathbf{\Phi}(\lambda;x,t,\mathbf{G}(\pa,\pb),\amp) \mathbf{G}(\pa,\pb)^{-1} \ee^{\ii (\lambda x + \lambda^2 t)\sigma_3},\quad \text{for $|\lambda|<\rho$}.
\label{eq:P-inside}
\end{equation}
We therefore conclude that the solution $\mathbf{P}$ to \rhref{rhp:near-field} is the Beals-Coifman solution matrix \eqref{M-def} constructed from the Jost solutions in the region exterior to the jump contour, while in the interior it is instead given by \eqref{eq:P-inside} in terms of the solution $\mathbf{\Phi}(\lambda;x,t,\mathbf{G}(\pa,\pb),\amp)$ of an initial-value problem to the simultaneous system of Lax pair equations with the potential $Q$.  This shows that while general rogue waves of infinite order cannot be encoded in the solution of a standard Riemann-Hilbert problem derived from the traditional inverse-scattering transform, they indeed fit into the framework of the ``robust inverse-scattering transform'' described in \cite{BilmanM2019} (see \cite{BilmanB2019} for the version germane to the vanishing boundary conditions satisfied by $Q$).

Our last result describes general conditions under which sequences of potentials converge to a limiting potential having a perturbation determinant of the form \eqref{a Q}.
\begin{theorem}[Universality of rogue waves of infinite order]
\label{thm:a Q 2}
Suppose that $\{Q_n\}_{n\geq 1}$ is a sequence of Schwartz functions that satisfy:
\begin{enumerate}[label=(\roman*)]
\item $Q_n$ converges to a function $Q$ in the $L^2(\mathbb{R})$ sense as $n\to\infty$.
\item For each $n\ge 1$, $\lambda\mapsto a(\lambda;Q_n)$ has no zeros on the real line, and
\begin{equation}
\lim_{n\to\infty}\int_\mathbb{R}\ln(|a(\lambda;Q_n)|)\,\dd\lambda = 0.
\end{equation}
\item The function $\lambda\mapsto a(\lambda;Q_n)$ has $n$ zeros $\lambda^{(n)}_1,\dots,\lambda^{(n)}_n$ in $\mathbb{C}_+$ counted with multiplicity, and
\begin{equation}
\max_{1\leq j\leq n} |\lambda^{(n)}_j| \leq C n^{-1}
\end{equation}
for some constant $C>0$.
\end{enumerate}
Then $Q$ satisfies
\begin{equation}
\mathfrak{a}(\lambda;Q) =  \exp\left(\frac{\|Q\|_{L^2(\mathbb{R})}^2}{2\ii \lambda} \right)  \quad\text{for $\Im(\lambda)>0$}.
\label{a Q 5}
\end{equation}
\end{theorem}

Theorem~\ref{thm:a Q 2} is proved in Section~\ref{s:pert}.  Let us now explain how it can be used to prove Theorem~\ref{thm:a Q}.
One choice for $\{Q_n\}$ is the sequence of rescaled multisolitons in \eqref{rescaled-qk}.  Indeed, property (i) follows from Proposition~\ref{thm:Sobolev-convergence}.  Using \eqref{a-qk} and the scaling symmetry \eqref{S-tilde}, we find
\begin{equation}
a(\lambda;Q_n) = a\left(\frac{n\lambda}{2};q_n\right) = \left( \dfrac{ \lambda - 2\ii\amp n^{-1} }{ \lambda + 2\ii\amp n^{-1} } \right)^{n} .
\label{a Qk}
\end{equation}
It is immediately clear that $\ln(|a(\lambda;Q_n)|)=0$ for all $\lambda\in\mathbb{R}$, so (ii) holds trivially. Moreover, the Blaschke product in \eqref{a Qk} clearly vanishes at only one point $\lambda=2\ii\beta n^{-1}\in\mathbb{C}_+$ to order exactly $n$, so 
(iii) holds as well. Altogether, we conclude that the rogue wave of infinite order $Q$ satisfies \eqref{a Q 5}, which then yields \eqref{a Q} by \eqref{M Q intro}, proving Theorem~\ref{thm:a Q}.  Alternatively, \eqref{a Q} can be obtained from directly taking the limit $n\to\infty$ in \eqref{a Qk} and using the fact that $q\mapsto\mathfrak{a}(\lambda;q)$ is continuous on $L^2(\mathbb{R})$ (this continuity will be established later in Proposition~\ref{p:pert-analytic}).

Theorem~\ref{thm:a Q 2} demonstrates that essentially \emph{any} sequence of potentials with increasingly many eigenvalues accumulating near the origin and suitable decay of $|a(\diamond;Q_n)|-1$ must approach a general rogue wave of infinite order at the level of the perturbation determinant.  This extends the convergence described in \cite{BilmanB2019} for sequences with one repeated eigenvalue and in \cite{GkogkouMM26} for random distributions of simple eigenvalues, showing that the same object arises universally from numerous different limits.  A different type of universality leading to the same limit without any assumption of spatial decay of the solutions $Q_n$ was established in \cite{BilmanLM2020} for a sequence of high-order rogue-wave solutions, in \cite{BilmanM2024a} for sequences of solutions interpolating between rogue waves and high-order solitons, and in \cite{BilmanM2022a} for sequences of solutions obtained by iterated B\"acklund transformations applied to an arbitrary seed solution.

The formula \eqref{a Q 5} is starkly different than what one typically encounters in the literature on classical scattering theory, such as the trace formula \cite[Ch.~I (6.23)]{FaddeevT}:
\begin{equation}
a(\lambda;q) = \exp\left( \frac{1}{\pi \ii } \int_{\mathbb{R}} \frac{\ln(|a(x;q)|)}{x-\lambda}\,\dd x \right) \prod_j \frac{\lambda - \lambda_j}{\lambda - \lambda_j^*} .
\label{eq:inner-outer-simpler}
\end{equation}
This formula is valid for Schwartz-class $q$ for which $\lambda\mapsto a(\lambda;q)$ has finitely many zeros $\lambda_j$ in $\mathbb{C}_+$ (counted with multiplicity) and no zeros on the real line.

Nevertheless, both \eqref{a Q 5} and \eqref{eq:inner-outer-simpler} can be described as special cases of the \emph{inner-outer factorization theorem}.  For any potential $q$ that satisfies the usual boundary conditions on the real axis and at infinity (see \eqref{a on R}--\eqref{a asymp} for details), the function $\lambda \mapsto a(\lambda;q)$ belongs to the Hardy space $H^\infty(\mathbb{C}_+)$.  This allows us to decompose it as
\begin{equation}
a(\lambda;q) = \omega B(\lambda) S(\lambda) F(\lambda) .
\label{in-n-out}
\end{equation}
Here, $\omega$ with $|\omega| = 1$ is a constant phase, and $F$ is an \emph{outer function} (which means that $\log|F|$ is harmonic in $\mathbb{C}_+$ and can be recovered by its Poisson integral over $\mathbb{R}$).  The \emph{inner function} consists of the remaining two factors: $B$ is a (possibly infinite) Blaschke product encoding the zeros of $a$ in $\mathbb{C}_+$, and the \emph{singular inner factor} $S$ is characterized by a positive measure $\mu$ on $\mathbb{R}$ whose support has zero Lebesgue measure via
\begin{equation}
S(\lambda) = \exp\left( {- \frac{1}{2\pi \ii }} \int_{\mathbb{R}} \frac{\dd\mu(x)}{x-\lambda} \right) .
\end{equation}
Furthermore, the factorization \eqref{in-n-out} is unique once we impose the normalization conditions $S(\ii ) > 0$ and $F(\ii ) > 0$.  (For a thorough discussion of such functions, we recommend \cite[Ch.~2]{Garnett2007}.)

In the case of \eqref{eq:inner-outer-simpler}, the Blaschke factor $B$ encodes the finite collection of zeros in $\mathbb{C}_+$, and the outer function $F$ records the behavior of $|a(\lambda;q)|$ on the real axis.  On the other hand, the rapid decay conditions imposed on the initial data here preclude the singular factor $S$.

By comparison, an inspection of \eqref{a Q 5} reveals that $\lambda\mapsto \mathfrak{a}(\lambda;Q)$ has no zeros in $\mathbb{C}_+$ and is unimodular on $\mathbb{R}$, and so the Blaschke and outer factors are equal to unity.  This leaves only the singular factor, and the corresponding singular measure is the Dirac mass 
\begin{equation}
\dd\mu = \pi \|Q\|_{L^2(\mathbb{R})}^2 \delta_0\,\dd x .
\end{equation}
Evidently, profiles with $L^2(\mathbb{R})$ spatial decay may exhibit perturbation determinants having an essential spectral singularity that is not a limit point of any sequence of eigenvalues in $\mathbb{C}_+$.  This behavior can only be captured by the singular factor, which is often excluded by traditional scattering methods.

 \subsection{Acknowledgements} 
D. Bilman was supported by the National Science Foundation on grant numbers DMS-2108029 and DMS-2510003; T. Laurens was supported by an AMS-Simons Travel Grant; P.\@ D.\@ Miller was supported by the National Science Foundation on grants DMS-2204896 and DMS-2508694.  The authors thank the Centre International de Rencontres Mathématiques (CIRM) for support and hospitality during the program ``Dispersive Integrable Equations: Pathfinders in Infinite-Dimensional Hamiltonian Systems,'' where some of the work on this paper was undertaken.

\section{Preliminaries}

Our convention for the Fourier transform $\widehat{f}$ of a suitable function $f$ is
\begin{equation}
\widehat{f}(\xi)=\frac{1}{\sqrt{2 \pi}} \int_{\mathbb{R}} \ee^{-\ii \xi x} f(x) \, \dd x ,
\label{Fourier}
\end{equation}
so that
\begin{equation}
\| f\|_{L^2(\mathbb{R})} = \|\widehat{f}\|_{L^2(\mathbb{R})}
\quad\text{and}\quad
\widehat{fg}(\xi) = \frac{1}{\sqrt{2\pi}} [\widehat{f}*\widehat{g}](\xi) .
\end{equation}
For $s\in\mathbb{R}$, we define the homogeneous and inhomogeneous Sobolev norms via
\begin{equation}
\|f\|_{\dot{H}^s(\mathbb{R})}^2 = \int_{\mathbb{R}} |\xi|^{2s} |\widehat{f}(\xi)|^2\,\dd\xi
\quad\text{and}\quad
\|f\|_{{H}^s(\mathbb{R})}^2 = \int_{\mathbb{R}} (1+\xi^{2})^s |\widehat{f}(\xi)|^2\,\dd\xi .
\end{equation}

The following proposition contains some well-known facts about the conserved quantities $\mathcal{H}_\ell(q)$ in~\eqref{general-Hamiltonian}.  Nevertheless, these classical properties play a key role in what follows, and so we will furnish a proof.

\begin{proposition}[Properties of the conserved Hamiltonians]\label{p:conserved}
For each $\ell  \in\mathbb{Z}_{\geq 0}$, $\mathcal{H}_{\ell}(q)$ extends uniquely from $\mathcal{S}(\mathbb{R})$ to a continuous functional on $H^{\frac{\ell}{2}}(\mathbb{R})$. Moreover, it is of the form
\begin{equation}
\mathcal{H}_\ell(q) = \int_{\mathbb{R}} \xi^{\ell} |\widehat{q}(\xi)|^2\,\dd\xi + \mathcal{R}_\ell(q),
\label{Hl}
\end{equation}
where
\begin{equation}
|\mathcal{R}_\ell(q)| \leq \frac{1}{2}\|q\|_{\dot{H}^{\frac{\ell}{2}}(\mathbb{R})}^2
+ C_\ell \|q\|_{L^2(\mathbb{R})}^{2(\ell+1)}
\quad\text{for all } q\in H^{\frac{\ell}{2}}(\mathbb{R})
\label{Rl}
\end{equation}
for some constant $C_\ell>0$.
\end{proposition}

\begin{proof}
The case $\ell=0$ is trivial, since
\begin{equation}
\mathcal{H}_0(q)=\int_{\mathbb{R}}|q(x)|^2\,\dd x=\|q\|_{L^2(\mathbb{R})}^2
\end{equation}
and $\mathcal{R}_0(q)=0$.  So it suffices to consider the case $\ell\geq 1$.

An elementary (although rather tedious) induction argument demonstrates that the function $w_{\ell}$ appearing in \eqref{w-recursion} is a finite linear combination of monomials of the form
\begin{equation}
m(x) = \prod_{j=1}^N \partial_x^{\alpha_j} r_j(x),\qquad r_j \in \{q,q^*\},\qquad \alpha_j\in\mathbb{Z}_{\geq 0},
\label{monomial-form}
\end{equation}
such that the degree of $m(x)$ (the number of factors) $N$ is odd, and the total number of derivatives $D$ given by 
\begin{equation}
D = \sum_{j=1}^N \alpha_j
\end{equation}
satisfies
\begin{equation}
N + D = \ell + 1.
\label{total-count-quad}
\end{equation}

Next, we isolate the linear part of $w_\ell$. For a linear monomial appearing in $w_\ell$, since the degree is obviously $1$, we have
\begin{equation}
1 + \alpha_1 = \ell + 1,
\end{equation}
which implies that we necessarily have $\alpha_1 = \ell$. This shows that any linear term in $w_{\ell}$ is a constant multiple of $\partial_x^{\ell} q$.
Moreover, it is easy to see that such a term arises from repeated application of $-\ii \partial_x$, hence the coefficient is exactly $(-\ii)^{\ell}$.
Thus, we may write
\begin{equation}
w_{\ell} = (-\ii)^{\ell} \partial_x^{\ell} q + \widetilde{w}_{\ell},
\label{w-structure}
\end{equation}
where $\widetilde{w}_{\ell}$ is a finite linear combination of differential terms of odd degree at least $3$.

Recalling the formula \eqref{general-Hamiltonian} for $\mathcal{H}_{\ell}(q)$, we multiply \eqref{w-structure} by $q^*$ and obtain
\begin{equation}
q^*w_\ell =q^*(-\ii)^\ell \partial_x^\ell q + q^* \widetilde{w}_\ell.
\end{equation}
Since every term in $\widetilde{w}_\ell$ has odd degree of at least $3$, every term $m$ in $q^* \widetilde{w}_\ell$ has even degree of at least $4$. Namely, each term in $q^* \widetilde{w}_\ell$ is of the form 
\begin{equation}
m = \prod_{j=1}^{2 n} \partial_x^{\alpha_j} r_j(x), \quad r_j \in\left\{q, q^*\right\}
\label{mono}
\end{equation}
for some $n\in\mathbb{Z}_{\geq 2}$. By the structure result \eqref{total-count-quad}, every monomial in $\widetilde{w}_{\ell}$ must have the sum of its degree $N$ and the total derivative count $D$ equal to $\ell+1$. 
Given that each monomial $q^* \widetilde{w}_\ell$ has degree $2n$, we have that each monomial in $\widetilde{w}_\ell$ has degree $N=2n-1$. Thus, the total derivative count $D$ for a monomial in $\widetilde{w}_\ell$ is $D= \ell+1 - (2n-1) = \ell + 2 - 2n$.
After multiplying by the extra factor $q^*$, the total number of factors increases by 1 and the total derivative count remains unchanged. Therefore every term in $q^* \widetilde{w}_{\ell}$ satisfies
\begin{equation}
\sum_{j=1}^{2 n} \alpha_j = \ell + 2 - 2n.
\label{I-alpha-sum}
\end{equation}
Since there are only finitely many such terms, there exist constants $c_{\ell,\nu}\in\mathbb C$ such that
\begin{equation}
\mathcal H_\ell(q) =
\int_{\mathbb{R}} q(x)^*(-\ii)^\ell \partial_x^\ell q(x)\,\dd x
+
\sum_{\nu=1}^{N_\ell} c_{\ell,\nu} \int_{\mathbb{R}} \prod_{j=1}^{2n_\nu} \partial_x^{\alpha_j^{(\nu)}} r_j^{(\nu)}(x)\,\dd x, \quad r_j \in \{q, q^*\}.
\label{eq:H-expanded}
\end{equation}
We define $\mathcal R_\ell(q)$ to be the finite sum on the right-hand side:
\begin{equation}
\mathcal{R}_{\ell}(q) := \sum_{\nu=1}^{N_{\ell}} c_{\ell, \nu} I_{\nu},\qquad I_{\nu}:=\int_{\mathbb{R}} \prod_{j=1}^{2 n_\nu} \partial_x^{\alpha_j^{(\nu)}} r_j^{(\nu)}(x) \,\dd x, \qquad r_j\in\{q,q^*\}.
\label{R-ell-q-def}
 \end{equation}

To prove the proposition, we begin with $q\in\mathcal{S}(\mathbb{R})$.
Since $\widehat{\partial_x^\ell q}(\xi)=(\ii\xi)^\ell \widehat q(\xi)$, Plancherel's Theorem yields
\begin{equation}
\int_{\mathbb{R}} q(x)^*(-\ii)^\ell \partial_x^\ell q(x)\,\dd x = 
\int_{\mathbb{R}} \widehat{q}(\xi)^* (-\ii )^{\ell} (\ii \xi)^{\ell} \widehat{q}(\xi)\,\dd\xi = \int_{\mathbb{R}}  \xi^\ell |\widehat q(\xi)|^2\,\dd\xi.
\label{Plancherel-estimate}
\end{equation}
Thus, for Schwartz-class functions $q\colon x\mapsto q(x,t)$, we have established \eqref{Hl}. 

It remains to prove the bound \eqref{Rl}. To this end, we estimate
\begin{equation}
| \mathcal{R}_{\ell}(q) | \leq \sum_{\nu=1}^{N_{\ell}} | c_{\ell, \nu}|  | I_{\nu}| .
\end{equation}
Defining the constant
\begin{equation} 
A_{\ell}:=\sum_{\nu=1}^{N_{\ell}}\left|c_{\ell, \nu}\right|,
\end{equation}
we see that it suffices to prove that for each $\nu$,
\begin{equation}
|I_\nu| \leq \frac{1}{2A_\ell}\|q\|_{\dot H^s(\mathbb{R})}^2 + C_{\ell,\nu}\|q\|_{L^2(\mathbb{R})}^{2(\ell+1)}
\label{I-desired-estimate}
\end{equation}
for some $C_{\ell,\nu}>0$.
Then, summing against $|c_{\ell,\nu}|$ indeed yields
\begin{equation}
|\mathcal{R}_{\ell}(q)| \leq
\frac{1}{2}\|q\|_{\dot H^s(\mathbb{R})}^2 +
\left(\sum_{\nu=1}^{N_\ell}|c_{\ell,\nu}|\,C_{\ell,\nu}\right)
\|q\|_{L^2(\mathbb{R})}^{2(\ell+1)}.
\end{equation}

Fix $\nu$, and let $I = I_{\ell,\nu}$ denote a typical term in $\mathcal{R}_{\ell}(q)$. Set
\begin{equation}
s:=\frac{\ell}{2}.
\end{equation}
From \eqref{I-alpha-sum}, we find
\begin{equation}
\sum_{j=1}^{2n}\alpha_j=\ell+2-2n \leq \ell - 2 < \ell = 2s.
\label{sum-less-2s}
\end{equation}
That is, the total derivative count in $I$ is strictly less than $2s$. By repeated integration by parts, we can reduce to the case in which each individual exponent $\alpha_j$ is at most $s$. Indeed, suppose that one of the exponents, say, $\alpha_1$ is larger than $s$. Then no other exponent can also be larger than $s$ because if $\alpha_p > s$ and $\alpha_k>s$, then $\alpha_p  + \alpha_k > 2s$, violating \eqref{sum-less-2s}. Therefore, there is at most one factor in $I$ that can carry more than $s$ derivatives, say, $\alpha_1>s$. We integrate by parts to move a derivative from the first factor in $I$ onto the product of all remaining factors.
If any exponent in one of the resulting terms is still larger than $s$, we integrate by parts again; this procedure terminates after finitely many steps. Thus, we conclude that $I$ can be written as a finite sum of terms of the same general form with
\begin{equation}
0 \leq \alpha_j \leq s \quad \text { for all } j=1, \ldots, 2 n.
\label{alpha-bounded}
\end{equation}
Therefore, in order to estimate $\mathcal{R}_\ell (q)$, it suffices to estimate integrals of the form \eqref{R-ell-q-def} with the additional assumption \eqref{alpha-bounded}.

Assume now that \eqref{I-alpha-sum} and \eqref{alpha-bounded} both hold. Applying H\"older's inequality with exponent $2n$ in each factor in \eqref{R-ell-q-def} yields
\begin{equation}
|I| \leq \prod_{j=1}^{2n}
\|\partial_x^{\alpha_j} r_j\|_{L^{2n}(\mathbb R)}.
\label{I-Holder}
\end{equation}
Next, we estimate each of the factors $\|\partial_x^{\alpha_j} r_j\|_{L^{2n}(\mathbb R)}$ by the Gagliardo-Nirenberg inequality in one dimension. Since $0\leq \alpha_j\leq s$, there exists a constant $K_{\ell,n}>0$ such that
\begin{equation}
\|\partial_x^{\alpha_j} r_j\|_{L^{2n}(\mathbb R)}
\leq
K_{\ell,n}
\|q\|_{\dot H^s(\mathbb R)}^{\theta_j}
\|q\|_{L^2(\mathbb R)}^{1-\theta_j},
\label{I-GN}
\end{equation}
where the interpolation exponent $\theta_j\in(0,1)$ is determined via
\begin{equation}
\theta_j = \frac{\alpha_j+\frac{1}{2}-\frac{1}{2n}}{s}.
\label{I-theta-def}
\end{equation}
Substituting \eqref{I-GN} into \eqref{I-Holder} gives
\begin{equation}
|I| \leq
K_{\ell,n} \|q\|_{\dot H^s(\mathbb{R})}^{\Theta} \|q\|_{L^2(\mathbb{R})}^{2n-\Theta},
\label{before-Young}
\end{equation}
where
\begin{equation}
\Theta:=\sum_{j=1}^{2n}\theta_j .
\label{I-Theta-def}
\end{equation}
Next, using \eqref{I-theta-def} and \eqref{I-alpha-sum}, we find
\begin{equation}
\Theta=\frac{1}{s} \sum_{j=1}^{2 n}\left(\alpha_j+\frac{1}{2}-\frac{1}{2 n}\right)= \frac{n - 1}{s} + \frac{1}{s} \sum_{j=1}^{2 n} \alpha_j = \frac{\ell+1-n}{s},
\end{equation}
and since $s=\ell/2$, we arrive at
\begin{equation}
\Theta = 2-\frac{2(n-1)}{\ell}.
\label{Theta-nu-val}
\end{equation}
Recalling that $n\geq 2$, we see that $\Theta<2$. On the other hand, from \eqref{I-alpha-sum}, we have $\ell+ 2 - 2n \geq 0$, which implies that $n\leq \frac{\ell + 2}{2} < \ell +1$, and hence the lower bound $\Theta > 0$. Therefore, the estimate \eqref{before-Young} holds for a constant 
\begin{equation}
0 < \Theta < 2.
\label{before-Young-2}
\end{equation}

We now apply Young's inequality to the right-hand side of \eqref{before-Young}, with exponents
\begin{equation}
\mathfrak{p} := \frac{2}{\Theta_\nu}\quad\text{and}\quad \mathfrak{q} := \frac{2}{2-\Theta_\nu}, \quad\text{satisfying}\quad\frac{1}{\mathfrak{p}}+\frac{1}{\mathfrak{q}}=1.
\end{equation}
Then for any $\varepsilon>0$, we obtain the estimate
\begin{equation}
|I_\nu| \leq
\varepsilon \|q\|_{\dot H^s(\mathbb{R})}^2
+
C_{\ell,\nu}(\varepsilon) \|q\|_{L^2(\mathbb{R})}^{\sigma}, \quad \sigma:=\frac{2(2n_\nu-\Theta_\nu)}{2-\Theta_\nu}.
\end{equation}
Next, inserting \eqref{Theta-nu-val} we obtain
\begin{equation}
\sigma= 2(\ell+1),
\end{equation}
and therefore
\begin{equation}
|I_\nu| \leq \varepsilon \|q\|_{\dot H^s(\mathbb{R})}^2 + C_{\ell,\nu}\|q\|_{L^2(\mathbb{R})}^{2(\ell+1)}.
\end{equation}
Finally, choosing
\begin{equation}
\varepsilon = \frac{1}{2A_\ell},
\end{equation}
we obtain the desired estimate \eqref{I-desired-estimate}. This concludes the proof of \eqref{Rl}.

It remains to address the continuity of $\mathcal{H}_\ell$ on $H^{\frac{\ell}{2}}(\mathbb{R})$.  Suppose that $q_n\to q$ in $H^{\frac{\ell}{2}}(\mathbb{R})$ as $n\to\infty$.  For the quadratic term in \eqref{Hl}, we use Cauchy--Schwarz to bound
\begin{equation}
\bigg| \int _{\mathbb{R}}\xi^\ell \big[ |\widehat{q_n}(\xi)|^2 - |\widehat{q}(\xi)|^2 \big]\,\dd \xi \bigg|
\leq \| q_n - q\|_{H^{\frac{\ell}{2}}} \|q_n\|_{H^{\frac{\ell}{2}}} + \|q\|_{H^{\frac{\ell}{2}}} \|q_n - q\|_{H^{\frac{\ell}{2}}} ,
\end{equation}
and observe that the right-hand side converges to zero as $n\to\infty$.  Next, we claim that $\mathcal{R}_\ell(q_n) \to \mathcal{R}_\ell(q)$ as $n\to\infty$ following an argument parallel to that for \eqref{Rl}.  Indeed, using a simple telescoping argument, we can rewrite $\mathcal{R}_\ell(q_n) - \mathcal{R}_\ell(q)$ so that each term is a monomial of the form \eqref{mono} where one $r_j$ is of the form $q_n - q$.  Following the previous steps, we arrive at
\begin{equation}
\big| \mathcal{R}_\ell(q_n) - \mathcal{R}_\ell(q) \big|
\leq K \big( \|q\|_{H^{\frac{\ell}{2}}} + \|q_n\|_{H^{\frac{\ell}{2}}} \big) \|q_n-q\|_{H^{\frac{\ell}{2}}}
\end{equation}
for some polynomial $K$.  This right-hand side also converges to zero as $n\to\infty$, and so we conclude that $\mathcal{H}_\ell(q_n) \to \mathcal{H}_\ell(q)$ as $n\to\infty$.
\end{proof}

The following lemma, which follows from a direct computation using \eqref{total-count-quad}, will also be useful in the proof of Proposition~\ref{thm:Sobolev-convergence}.
Note that the scaling action in \eqref{scaling} below matches that in \eqref{nls-scale}, but with no $t$-dependence.
\begin{lemma}[Scaling symmetry of the Hamiltonians] The Hamiltonians $\mathcal{H}_{\ell}(q)$ enjoy the following scaling symmetry:
\begin{equation}
\mathcal H_\ell(q_\mu)=\mu^{\ell+1}\mathcal H_\ell(q), 
\quad q_\mu(x):=\mu q(\mu x),
\qquad \mu>0,\ \ell\in\mathbb Z_{\ge 0}.
\label{scaling}
\end{equation}
\end{lemma}

The next proposition records well-known facts for the reciprocal $a(\lambda;q)$ of the transmission coefficient for Schwartz-class functions $q$, i.e., the Wronskian defined by \eqref{a-def}.
  \begin{proposition}[Reciprocal of the transmission coefficient, \cite{BealsC1984,FaddeevT}]\label{p:scat}
Suppose that $q$ is a Schwartz-class function. Then the reciprocal $a(\lambda;q)$ of the transmission coefficient associated with the scattering problem for \eqref{L-op} and defined in \eqref{a-def} is analytic in $\mathbb{C}_+$ and continuous on $\overline{\mathbb{C}_+}$.
Its zeros $\{\lambda_j\}\subset\mathbb{C}_+$, counted with multiplicity, correspond to eigenvalues of $\mathscr{L}(q)$, and form a countable set that may accumulate only on $\mathbb{R}$.
Moreover, $a(\lambda;q)$ enjoys the following properties:
\begin{equation}
|a(\lambda;q)| \leq 1 \quad\text{for all } \lambda\in\mathbb{R},
\label{a on R}
\end{equation}
\begin{equation}
a(\lambda;q) \to 1 \quad\text{as } |\lambda| \to \infty,
\label{a asymp}
\end{equation}
and, finally, for $\kappa\in\mathbb{R}_+$ we have the asymptotic expansion
\begin{equation}
\log (a(\ii\kappa;q))
= \ii\sum_{\ell=0}^{N}(-2\ii\kappa)^{-(\ell+1)}\mathcal{H}_\ell(q)
+ O(\kappa^{-N-2}),
\qquad \kappa\to+\infty.
\label{log-a-asymp}
\end{equation}
holding for each $N\in\mathbb{Z}_{\geq 0}$.
\end{proposition}

For Schwartz-class functions $q$ such that $a(\lambda;q)$ has finitely many zeros $\{\lambda_j\}_{j=1}^{n}$ in $\mathbb{C}_+$, $n\in\mathbb{Z}_{\geq 0}$, counted with multiplicity, and no zeros on the real axis, we have the well-known trace formula \cite{FaddeevT}:
\begin{equation}
\begin{aligned}
\mathcal{H}_{\ell}(q)&=-\frac{2^{\ell+1}}{\pi} \int_\mathbb{R} \lambda^{\ell} \ln( |a(\lambda ; q)| ) \,\dd \lambda+\frac{2^{\ell+1}}{i(\ell+1)} \sum_{j=1}^n\left(\lambda_j^{\ell+1}-(\lambda_j^*)^{\ell+1}\right)\\
&=-\frac{2^{\ell+1}}{\pi} \int_\mathbb{R} \lambda^{\ell} \ln( |a(\lambda ; q)|) \,\dd \lambda+\frac{2^{\ell+2}}{\ell+1} \sum_{j=1}^n \Im(\lambda_j^{\ell+1})
, \quad \ell \geq 0.
\end{aligned}
\label{tr}
\end{equation}
Note that for the multisoliton solutions $q_n$, the reciprocal of the transmission coefficient given by \eqref{a-qk} satisfies $|a(\lambda;q_n)|\equiv 1$ for $\lambda\in\mathbb{R}$. Recalling that $\lambda_1=\lambda_2=\cdots =\lambda_n = \ii \amp$ with $\amp>0$, we find that
\begin{equation}
\|q_n(\diamond, t; \mathbf{G}(\pa,\pb), \amp)\|_{L^2(\mathbb{R})}^2 = \mathcal{H}_0( q_n(\diamond, t; \mathbf{G}(\pa,\pb), \amp) ) = \frac{2^2}{1} \sum_{j=1}^k \amp = 4\amp n.
\label{L2-Qk}
\end{equation}

\section{Sobolev regularity.  Proofs of Theorems~\ref{thm:Sobolev-regularity} and \ref{thm:conserved}, and of Proposition \ref{thm:Sobolev-convergence}}
\label{s:proof-main}

We begin with Theorem~\ref{thm:Sobolev-regularity}.
\begin{proof}[Proof of Theorem~\ref{thm:Sobolev-regularity}]
Recall the definition of the rescaled multisolitons $Q_n$ given in \eqref{rescaled-qk}. Using the scaling symmetry \eqref{scaling} with $\ell=0$, we find that
\begin{equation}
\mathcal{H}_0(Q_n (\diamond, t;\mathbf{G},\amp) ) = 2 n^{-1} \mathcal{H}_0(q_n(\diamond, t;\mathbf{G},\amp)).
\label{L2-scaling}
\end{equation}
Combining this with \eqref{L2-Qk} and \eqref{M Q intro} yields
\begin{equation}
\| Q_n(\diamond,t;\mathbf{G},\amp) \|_{L^2(\mathbb{R})} = \sqrt{8\amp} =  \| Q(\diamond,t;\mathbf{G},\amp) \|_{L^2(\mathbb{R})}.
\label{M Q}
\end{equation}
Thus, $\{Q_n (\diamond,t;\mathbf{G},\amp) \}_{n=1}^{\infty}$ is clearly a bounded sequence of functions in $L^2(\mathbb{R})$ satisfying
\begin{equation}
\lim_{n\to \infty} \| Q_n (\diamond,t;\mathbf{G},\amp) \|_{L^2(\mathbb{R})} = \| Q (\diamond,t;\mathbf{G},\amp)\|_{L^2(\mathbb{R})}.
\label{norms-conv}
\end{equation}

Next, fix an integer $s\geq 1$. Recalling that $|a(\lambda;q_n)|=1$ for the multisolitons $q_n$, we see from the trace formula \eqref{tr} that 
\begin{equation}
|\mathcal{H}_{{2s}}(q_n)| \leq \frac{2^{{2s}+2}}{{2s}+1} \amp^{{2s}+1} n \leq 4 \amp\left(2  \max\{ \amp, 1\} \right)^{{2s}} n\quad \text{for } n\in\mathbb{Z}_{\geq 1}.
\label{Hl Qk}
\end{equation}
Using the scaling symmetry \eqref{scaling}, we find
\begin{equation}
\mathcal{H}_{2s}(Q_n (\diamond, t;\mathbf{G},\amp) ) = 2^{{2s}+1} n^{-{2s}-1} \mathcal{H}_{2s}(q_n(\diamond, t;\mathbf{G},\amp)) .
\label{Hl Qk 2}
\end{equation}
Together, \eqref{Hl Qk} and \eqref{Hl Qk 2} imply 
\begin{equation}
| \mathcal{H}_{2s}(Q_n (\diamond, t;\mathbf{G},\amp) ) | \leq 
2^{{2s}+1} 4 \amp\left(2  \max\{ \amp, 1\} \right)^{{2s}} n^{-{2s}},\quad \quad  n\in\mathbb{Z}_{\geq 1}.
\label{Hl Qk 3}
\end{equation}
Recalling that $\mathcal{H}_{2s}(Q_n (\diamond, t;\mathbf{G},\amp) )$ is independent of $t$, we conclude that $\{\mathcal{H}_{2s}(Q_n )\}_{n\in\mathbb{Z}_{\geq 0}}$ is a bounded sequence of real numbers.
On the other hand, from \eqref{Rl} we see that
\begin{equation}
\| Q_n \|_{\dot{H}^s}^2 \leq 2\mathcal{H}_{2s}(Q_n) + C_{2s} \|Q_n\|_{L^2(\mathbb{R})}^{4s+2} ,
\end{equation} 
where $C_{2s}$ is the constant in \eqref{Rl} for $\ell = 2s$.  We already know that $Q_n$ is a bounded sequence in $L^2(\mathbb{R})$ by \eqref{M Q}.  Together, we deduce that the right-hand side is bounded uniformly in $n$, and so the sequence $\{Q_n (\diamond, t;\mathbf{G},\amp)\}_{n=1}^\infty$ is bounded in $H^s(\mathbb{R})$.  

By the Banach--Alaoglu Theorem, we may pass to a subsequence along which $\partial^s_x Q_n$ converges weakly to some profile $\widetilde{Q}\in L^2(\mathbb{R})$.  On the other hand, we know from Theorem~\ref{thm:near-field} that $Q_n \to Q$ pointwise, and so for any smooth and compactly supported function $\phi$ we have
\begin{align}
\int _\mathbb{R}\phi\,\widetilde{Q}\,\dd x &= \lim_{n\to\infty} \int_\mathbb{R}\phi \,\partial^s_x Q_n\,\dd x 
= (-1)^s \lim_{n\to\infty} \int_\mathbb{R} Q_n\,\partial^s_x\phi\,\dd x  
= (-1)^s \int_\mathbb{R} Q\,\partial^s_x\phi\,\dd x.
\end{align}
This demonstrates that $\widetilde{Q}$ is precisely the $s$th weak derivative of $Q$.  In particular, as $\widetilde{Q}$ is a function in $L^2(\mathbb{R})$, we conclude that $Q$ is an element of $H^s(\mathbb{R})$.  As $s\geq 1$ was an arbitrary integer, this demonstrates that $Q$ is in $H^s(\mathbb{R})$ for all real $s\geq 0$.
\end{proof}

Next, we turn to Proposition~\ref{thm:Sobolev-convergence}.
\begin{proof}[Proof of Proposition~\ref{thm:Sobolev-convergence}]
We now use a ``missing term in Fatou's Lemma'' argument \cite[Theorem 1.9]{LiebLoss2001} or a lemma by Brezis and Lieb established in \cite{BrezisL1983} since the sequence of rescaled multisolitons $\{Q_n (\diamond,t;\mathbf{G},\amp)\}_{n=1}^\infty$ is uniformly $L^2$-summable by \eqref{M Q} and $Q_n (\diamond,t;\mathbf{G},\amp)\to Q (\diamond,t;\mathbf{G},\amp)$ pointwise as $n\to\infty$ by Theorem~\ref{thm:near-field}. The implication of \cite[Eqn. (1)]{BrezisL1983} in this case is:
\begin{equation}
\lim _{n \rightarrow \infty}\left(\left\|Q_n (\diamond,t;\mathbf{G},\amp)\right\|_{L^2(\mathbb{R})}^2-\left\|Q_n (\diamond,t;\mathbf{G},\amp)-Q (\diamond,t;\mathbf{G},\amp)\right\|_{L^2(\mathbb{R})}^2\right)=\|Q (\diamond,t;\mathbf{G},\amp)\|_{L^2(\mathbb{R})}^2,
\end{equation}
which immediately yields
\begin{equation}
\lim _{n \rightarrow \infty} \left\|Q_n (\diamond,t;\mathbf{G},\amp)-Q (\diamond,t;\mathbf{G},\amp)\right\|_{L^2(\mathbb{R})}^2 =0.
\label{Qk conv L2} 
\end{equation}
This completes the proof in the case $s=0$.

An application of Cauchy--Schwarz in Fourier variables demonstrates that
\begin{equation}
\begin{aligned}
\| Q_n - Q \|_{H^s(\mathbb{R})}^2
&\leq \| Q_n - Q \|_{L^2(\mathbb{R})} \| Q_n - Q \|_{H^{2s}(\mathbb{R})} \\
&\leq \| Q_n - Q \|_{L^2(\mathbb{R})} \left( \|Q\|_{H^{2s}(\mathbb{R})} + \sup_{n\geq 1} \| Q_n \|_{H^{2s}(\mathbb{R})} \right) .
\end{aligned}
\end{equation}
Given an integer $s\geq 1$, we know from Theorem~\ref{thm:Sobolev-regularity} that $Q\in H^{2s}$ and the sequence $Q_n$ is bounded in $H^{2s}$.  Therefore the right-hand side converges to zero as $n\to\infty$ by \eqref{Qk conv L2}.  This proves \eqref{Qk conv Hs}, and concludes the proof of the proposition.
\end{proof}

To conclude this section, we now show how Theorem \ref{thm:conserved} follows from Proposition~\ref{thm:Sobolev-convergence}.
\begin{proof}[Proof of Theorem \ref{thm:conserved}]
Fix an integer $\ell\geq 1$.  By \eqref{Hl Qk 3}, we have
\begin{equation}
\lim_{n\to\infty} \mathcal{H}_\ell(Q_n) = 0 .
\end{equation}
On the other hand, we know that $\mathcal{H}_\ell$ is continuous on $H^{\frac{\ell}{2}}$ by Proposition~\ref{p:conserved}, and so employing \eqref{Qk conv Hs} with $s=\frac{\ell}{2}$ we obtain
\begin{equation}
\lim_{n\to\infty} \mathcal{H}_\ell(Q_n) = \mathcal{H}_\ell(Q) .
\end{equation}
Comparing the previous two equations, we conclude that \eqref{Hl Q} holds.
\end{proof}

\section{The perturbation determinant and the proof of Theorem~\ref{thm:a Q 2}}
 \label{s:pert}
 
We begin with the following proposition, which includes part (i) of Proposition~\ref{thm:a}.
 \begin{proposition}[Basic properties of the perturbation determinant]\label{p:pert-analytic}
 For each $\lambda\in\mathbb{C}_+$, the perturbation determinant $\mathfrak{a}(\lambda;q)$ in \eqref{a det} is a well-defined and real-analytic function of $q\in L^2(\mathbb{R})$. 
Moreover, for any $q\in L^2(\mathbb{R})$, we have 
\begin{equation}
\mathfrak{a}(\lambda;q) \to 1 \quad\text{as }\Im(\lambda) \to \infty .
\label{a asymp 2}
\end{equation}
 \end{proposition}
 
In fact, this result can be extended to $q \in H^s(\mathbb{R})$ for any $s > -\frac12$ by lifting the estimate in \cite[Lemma 4.1]{KillipVZ2018} for the case $\lambda = \ii\kappa$ to general $\lambda\in\mathbb{C}_+$.  Instead, we choose to focus on the case $s=0$, and present an alternative estimate which we find more accessible.
 
 \begin{proof}
 It suffices to show that the operators $\mathscr{K}(\lambda;q),\mathscr{M}(\lambda;q)$ defined in \eqref{a det 2} belong to the class $\hs$ of Hilbert--Schmidt operators on $L^2(\mathbb{R})$, equipped with the norm
\begin{equation}
\|\mathscr{A}\|_{\hs} = \sqrt{ \tr(\mathscr{A}^{\dagger} \mathscr{A})},
\end{equation}
where $\tr(\diamond)$ denotes the trace and $\mathscr{A}^{\dagger}$ denotes the adjoint of an operator $\mathscr{A}$ with respect to the $L^2$ inner product.
Indeed, the product of two Hilbert--Schmidt operators belongs to the trace class $\tc$, due to the inequality
\begin{equation}
\| \mathscr{K}(\lambda;q)\mathscr{M}(\lambda;q) \|_{\tc} \leq \|\mathscr{K}(\lambda;q)\|_{\hs} \|\mathscr{M}(\lambda;q)\|_{\hs} ,
\end{equation}
and the mapping $\mathscr{A}\mapsto \det(\mathrm{id}+\mathscr{A})$ is a complex-analytic function on $\tc$ that satisfies
\begin{equation}
|\det(\mathrm{id}+\mathscr{A}) - 1| \leq \| \mathscr{A}\|_{\tc} \exp\left( 1 + \| \mathscr{A} \|_{\tc} \right).
\label{det tc}
\end{equation}
See \cite[Chapter 3]{Simon2005} for details.

We will only show that $\mathscr{K}(\lambda;q) \in \hs$ since the argument of $\mathscr{M}(\lambda;q)$ is similar. 
Recall from Section~\ref{s:results} that we defined the operator $(-\ii\lambda \pm \partial_x )^{-\frac{1}{2}}$ in \eqref{a det 2} via the Fourier multiplier $(-\ii\lambda \pm \ii \xi  )^{-\frac{1}{2}}$ (with signs correlated), where we take the principal branch of the square root.
We also recall that if $\lambda$ is in the upper half-plane, then $-\ii\lambda$ and $-\ii\lambda \pm \ii \xi $ lie in the right half-plane, and $\xi\mapsto (-\ii\lambda \pm \ii \xi  )^{-\frac{1}{2}}$ is a bounded function of $\xi\in\mathbb{R}$.
On the Fourier side, the action of $\mathscr{K}=\mathscr{K}(\lambda;q)$ reads
\begin{equation}
\begin{aligned}
\widehat{\mathscr{K} f}(\xi)&= \frac{1}{\sqrt{2\pi}} (-\ii\lambda-\ii\xi)^{-\frac{1}{2}}\left[\widehat{q}\ast \left((-\ii\lambda+\ii\diamond)^{-\frac{1}{2}}\widehat{f}(\diamond)\right)(\xi)\right]\\ & = \frac{1}{\sqrt{2\pi}}  \int_{\mathbb{R}}(-\ii\lambda-\ii\xi)^{-\frac{1}{2}}\widehat{q}(\xi-\eta)(-\ii\lambda+\ii\eta)^{-\frac{1}{2}}\widehat{f}(\eta)\,\dd\eta\\
&=\int_{\mathbb{R}}K(\xi,\eta)\widehat{f}(\eta)\,\dd\eta,\quad K(\xi,\eta):= \frac{1}{\sqrt{2\pi}}  (-\ii\lambda-\ii\xi)^{-\frac{1}{2}}\widehat{q}(\xi-\eta)(-\ii\lambda+\ii\eta)^{-\frac{1}{2}}.
\end{aligned}
\end{equation}
By Plancherel's Theorem, $\mathscr{K}(\lambda;q)\in \hs$ if and only if the kernel $K(\xi,\eta)$ satisfies $K\in L^2(\mathbb{R}^2)$, which we now verify by Cauchy-Schwarz assuming that $\lambda\in\mathbb{C}_+$:
\begin{equation}
\begin{aligned}
\iint_{\mathbb{R}^2}|K(\xi,\eta)|^2\,\dd\xi\,\dd\eta & = \frac{1}{2\pi} \iint_{\mathbb{R}^2}\frac{|\widehat{q}(\xi-\eta)|^2}{|\lambda+\xi|\cdot |\lambda-\eta|}\,\dd\xi\,\dd\eta\\
&= \frac{1}{2\pi} \int_{\mathbb{R}} \left[|\widehat{q}(\mu)|^2\int_{\mathbb{R}}\frac{\dd\eta}{|\lambda+\mu+\eta|\cdot |\lambda-\eta|}\right]\,\dd\mu\\
&\le \frac{1}{2\pi} \int_{\mathbb{R}} \left[|\widehat{q}(\mu)|^2\sqrt{\int_{\mathbb{R}}\frac{\dd\eta}{|\lambda+\mu+\eta|^2}}\sqrt{\int_{\mathbb{R}}\frac{\dd\eta}{|\lambda-\eta|^2}}\right]\,\dd\mu.
\end{aligned}
\end{equation}
But the two integrals over $\eta$ have the same value and are explicitly evaluated as
\begin{equation}
\int_{\mathbb{R}}\frac{\dd\eta}{|\lambda+\mu+\eta|^2} = \int_{\mathbb{R}}\frac{\dd\eta}{|\lambda-\eta|^2} = \frac{1}{\Im(\lambda)}\int_{\mathbb{R}}\frac{\dd\sigma}{1+\sigma^2} = \frac{\pi}{\Im(\lambda)},
\end{equation}
and therefore as neither depends on $\mu$,
\begin{equation}
\iint_{\mathbb{R}^2}|K(\xi,\eta)|^2\,\dd\xi\,\dd\eta\le \frac{1}{2\Im(\lambda)}\int_{\mathbb{R}}|\widehat{q}(\mu)|^2\,\dd\mu = \frac{\|q\|_{L^2(\mathbb{R})}^2}{2\mathrm{Im}(\lambda)}.
\end{equation}
This shows that $\mathscr{K}(\lambda;q)\in \hs$, and similarly, $\mathscr{M}(\lambda;q)\in \hs$. 
The estimate \eqref{a asymp 2} then follows by inserting this into \eqref{det tc}.
\end{proof}

Next, we establish the correspondence between the perturbation determinant $\mathfrak{a}(\lambda;q)$ and the reciprocal of the transmission coefficient $a(\lambda;q)$ for Schwartz functions $q$. This corresponds to the last claim in Proposition~\ref{thm:a}.
\begin{proposition}[The perturbation determinant for Schwartz-class potentials]\label{p:pert-to-a}
If $q(\diamond, t) \in \mathcal{S}(\mathbb{R})$, then $\mathfrak{a}(\lambda;q) \equiv a(\lambda;q)$ for all $\lambda \in \mathbb{C}_+$.
\end{proposition}
This connection was first noticed in \cite{JostP1951} for Schr\"{o}dinger operators in three dimensions with radial potentials.  Such a result is sometimes called a Jost--Pais Theorem in honor of their discovery.  For KdV, the relevant setting is one-dimensional Schr\"odinger operators, and a simple proof for this case can be found in \cite[Lemma 2.8]{Killip2007} and \cite[Proposition 5.7]{Simon2005}.  Our proof is inspired by the latter argument. The former was employed in \cite[Lemma 3.3]{HarropGKV2022} to establish an analogous identity for the closely related derivative NLS Lax operator.  For a detailed discussion of these and further results, see \cite{KillipVW2026}.
\begin{proof}
Fix a Schwartz function $q$.  For $\lambda\in\mathbb{C}_+$, the perturbation determinant $\mathfrak{a}(\lambda;q)$ was defined in \eqref{a det}, and the reciprocal ${a}(\lambda;q)$ of the transmission coefficient in \eqref{p:scat}.  Moreover, both of these are complex-analytic functions of $\lambda \in \mathbb{C}_+$.

Suppose that $\mathfrak{a}(\lambda;q) = 0$ for some $\lambda\in\mathbb{C}_+$.  Then there must exist an eigenfunction $\psi\in L^2(\mathbb{R})$ so that
\begin{equation}
\left(-\ii\lambda -\partial_x \right)^{-\frac{1}{2}} q \left( -\ii\lambda + \partial_x \right)^{-1} q^* \left(-\ii\lambda -\partial_x \right)^{-\frac{1}{2}} \psi = \psi 
\end{equation}
(see \cite[Theorem~3.5]{Simon2005}).  Set
\begin{equation}
\phi_1 = -\left(-\ii\lambda - \partial_x\right)^{-\frac{1}{2}} \psi
\quad\text{and}\quad
\phi_2 = \left(-\ii\lambda + \partial_x\right)^{-1} q^* \left(-\ii\lambda - \partial_x\right)^{-\frac{1}{2}} \psi ,
\end{equation}
which lie in $L^2(\mathbb{R})$ because the Fourier multipliers $(-\ii\lambda\pm\ii\xi)^{-\frac{1}{2}}$ are bounded for $\xi\in\mathbb{R}$ when $\lambda\in\mathbb{C}_+$.  We compute:
\begin{align}
(\ii\lambda+\partial_x)\phi_1 
= - \left(-\ii\lambda -\partial_x \right) \phi_1 
= \left(-\ii\lambda - \partial_x\right)^{\frac{1}{2}}\psi 
= q \left(-\ii\lambda+\partial_x \right)^{-1}q^*\left(-\ii\lambda - \partial_x\right)^{-\frac{1}{2}}\psi 
= q\phi_2 ,
\end{align}
\begin{align}
(\ii\lambda-\partial_x)\phi_2
= -\left(-\ii\lambda + \partial_x \right)\phi_2 
= - q^* \left(-\ii\lambda - \partial_x\right)^{-\frac{1}{2}} \psi 
= q^*\phi_1 .
\end{align}
Altogether, we obtain
\begin{equation}
\ii\partial_x\phi_1 - \ii q\phi_2 = \lambda \phi_1 \quad\text{and}\quad -\ii\partial_x \phi_2 - \ii q^*\phi_1 = \lambda\phi_2 .
\end{equation}
In other words, $\boldsymbol{\phi}=(\phi_1,\phi_2)^\top$ is an eigenvector for the operator $\mathscr{L}(q)$ in \eqref{L-op} with eigenvalue $\lambda$, and so ${a}(\lambda;q) = 0$ by Proposition \ref{p:scat}.

Conversely, suppose that ${a}(\lambda;q) = 0$ for some $\lambda\in\mathbb{C}_+$.  Then by Proposition \ref{p:scat}, there exist $\phi_1,\phi_2\in L^2(\mathbb{R})$ so that 
\begin{equation}
\ii\partial_x\phi_1 - \ii q\phi_2 = \lambda \phi_1 \quad\text{and}\quad -\ii\partial_x \phi_2 - \ii q^*\phi_1 = \lambda\phi_2 .
\label{eigen}
\end{equation}
From the first equation (and the fact that $q\in L^\infty(\mathbb{R})$), we note that $\phi_1$ must lie in $H^1(\mathbb{R})$.  This implies that the function
\begin{equation}
\psi = - \left(-\ii\lambda-\partial_x\right)^{\frac{1}{2}} \phi_1
\end{equation}
is an element of $L^2(\mathbb{R})$.  Moreover, rewriting \eqref{eigen} as
\begin{equation}
\left(-\ii\lambda -\partial_x \right) \phi_1 = - q\phi_2 \quad\text{and}\quad \left(-\ii\lambda + \partial_x \right) \phi_2 = q^*\phi_1 ,
\end{equation}
we see that $\psi$ satisfies
\begin{equation}
\begin{aligned}
\left(-\ii\lambda -\partial_x \right)^{-\frac{1}{2}} q \left( -\ii\lambda + \partial_x \right)^{-1} q^*\left(-\ii\lambda -\partial_x \right)^{-\frac{1}{2}} \psi 
&= - \left(-\ii\lambda -\partial_x \right)^{-\frac{1}{2}} q \left( -\ii\lambda + \partial_x \right)^{-1} q^* \phi_1 \\
&= \left(-\ii\lambda -\partial_x \right)^{-\frac{1}{2}} q \phi_2\\
&= - \left(-\ii\lambda-\partial_x \right)^{\frac{1}{2}} \phi_1 \\
&= \psi .
\end{aligned}
\end{equation}
It then follows that the determinant $\mathfrak{a}(\lambda;q)$ vanishes (see \cite[Theorem~3.5]{Simon2005}).

Collecting the previous two paragraphs, we conclude that $\mathfrak{a}$ and $a$ have the same zeros in $\mathbb{C}_+$, counted with multiplicity.  On the other hand, both $\mathfrak{a}$ and ${a}$ are analytic functions of $\lambda\in\mathbb{C}_+$ that grow at most exponentially as $|\lambda|\to\infty$, by \eqref{det tc} and \eqref{a asymp}, respectively.  Together, we deduce the identity
\begin{equation}
\mathfrak{a}(\lambda;q) \equiv \ee^{c_0 + c_1\lambda} \, {a}(\lambda;q),\quad\lambda\in\mathbb{C}_+
\end{equation}
for some constants $c_0,c_1\in\mathbb{C}$.  Finally, we note that $c_0 = c_1 = 0$ since both $\mathfrak{a}$ and ${a}$ tend to $1$ as $\Im(\lambda)\to +\infty$ by \eqref{a asymp 2} and \eqref{a asymp}, respectively.
\end{proof}

We are now prepared to prove our universality result.
\begin{proof}[Proof of Theorem \ref{thm:a Q 2}]
Suppose that $\{Q_n\}_{n=1}^\infty$ is a sequence of Schwartz functions satisfying (i)--(iii) in Theorem~\ref{thm:a Q 2}.  We know that $q\mapsto \mathfrak{a}(\lambda;q)$ is a continuous (indeed, real-analytic) functional on $L^2(\mathbb{R})$ by Proposition~\ref{p:pert-analytic}.  Therefore, (i) implies
\begin{equation}
\lim_{n\to\infty} a(\lambda;Q_n) =
\lim_{n\to\infty} \mathfrak{a}(\lambda;Q_n) = \mathfrak{a}(\lambda;Q)\quad\text{for any }\lambda\in\mathbb{C}_+ .
\label{a Q 3 redo}
\end{equation}
On the other hand, since $Q_n$ is Schwartz, has finitely many eigenvalues by (iii), and $\ln(|a(\lambda;Q_n)|)$ is nonvanishing for $\lambda\in\mathbb{R}$ by (ii), the special case of the inner-outer factorization of $a(\lambda;q)$ given in \eqref{eq:inner-outer-simpler} applies with $q=Q_n$.  Then, using (ii), for each $\lambda\in\mathbb{C}_+$,
\begin{equation}
\left|\int_\mathbb{R}\frac{\ln(|a(x;Q_n)|)}{x-\lambda}\,\dd x\right|\le \int_\mathbb{R}\frac{|\ln(|a(x;Q_n)|)|}{|x-\lambda|}\,\dd x\le -\frac{1}{\mathrm{Im}(\lambda)}\int_\mathbb{R}\ln(|a(x;Q_n)|)\,\dd x \to 0
\end{equation}
as $n\to\infty$.  Therefore, only the Blaschke product factor survives in the limit and hence
\begin{equation}
\mathfrak{a}(\lambda;Q)=\lim_{n\to\infty}\prod_{j=1}^n\frac{\lambda-\lambda_j^{(n)}}{\lambda-\lambda_j^{(n)*}},
\end{equation}
where $\lambda_1^{(n)},\dots,\lambda_n^{(n)}$ are the zeros, counted with multiplicity, of $a(\lambda;Q_n)$ in $\mathbb{C}_+$.  But using (iii), 
\begin{equation}
\log\left(\frac{\lambda-\lambda_j^{(n)}}{\lambda-\lambda_j^{(n)*}}\right)=-\frac{2\ii\mathrm{Im}(\lambda_j^{(n)})}{\lambda} + O(n^{-2}),\quad n\to\infty
\end{equation}
holds for each fixed $\lambda\in\mathbb{C}_+$ with the implied constant in $O(n^{-2})$ independent of $j$.  Therefore
\begin{equation}
\prod_{j=1}^n\frac{\lambda-\lambda_j^{(n)}}{\lambda-\lambda_j^{(n)*}}=\exp\left(\sum_{j=1}^n\log\left(\frac{\lambda-\lambda_j^{(n)}}{\lambda-\lambda_j^{(n)*}}\right) \right)= \exp\left(\frac{1}{2\ii \lambda}\sum_{j=1}^n4\mathrm{Im}(\lambda_j^{(n)})\right)(1+O(n^{-1})),
\end{equation}
and hence also
\begin{equation}
\mathfrak{a}(\lambda;Q)=\lim_{n\to\infty}\exp\left(\frac{1}{2\ii\lambda}\sum_{j=1}^n4\mathrm{Im}(\lambda_j^{(n)})\right).
\end{equation}
From the trace formula \eqref{tr} with $\ell=0$ we can write this as
\begin{equation}
\mathfrak{a}(\lambda;Q)=\lim_{n\to\infty}\exp\left(\frac{1}{2\ii\lambda}\left[\|Q_n\|_{L^2(\mathbb{R})}^2 +\frac{2}{\pi}\int_\mathbb{R}\ln(|a(\lambda;Q_n)|)\,\dd\lambda\right]\right)
\end{equation}
where we also used \eqref{H0}.  But the second term converges to zero by (ii) and the $L^2$ norm is continuous on $L^2$, so by (i) the proof is finished.
\end{proof}

\section{Jost solutions}
\label{s:Jost}

\subsection{Jost solutions and the perturbation determinant}{\phantom{X}}\newline

We begin this section by proving the final piece of Proposition~\ref{thm:a}, namely, part (ii), in two steps.
\begin{proposition}[Existence of Jost solutions for $L^2(\mathbb{R})$ potentials]\label{p:jost}
Given $q\in L^2(\mathbb{R})$, the Jost functions $\boldsymbol{\phi}^-_1(x;\lambda)$ and $\boldsymbol{\phi}^+_2(x;\lambda)$ in~\eqref{jost} exist for all $x\in\mathbb{R}$ and $\lambda\in\mathbb{C}_+$ with 
\begin{equation}
\Im(\lambda)>\frac{1}{2} \|q\|_{L^2(\mathbb{R})}^2 .
\label{beta0}
\end{equation}
Moreover, for each $x\in\mathbb{R}$ and fixed $\lambda$ satisfying \eqref{beta0}, $\boldsymbol{\phi}^-_1(x;\lambda)$ and $\boldsymbol{\phi}^+_2(x;\lambda)$ are real-analytic functionals of $q\in L^2(\mathbb{R})$.
\end{proposition}
\begin{proof}
The construction of $\boldsymbol{\phi}^-_1(x;\lambda)$ and $\boldsymbol{\phi}^+_2(x;\lambda)$ follow parallel arguments; we will present the details for $\boldsymbol{\phi}^-_1(x;\lambda)$ to avoid repetition.

Define functions $u$ and $v$ so that
\begin{equation}
\boldsymbol{\phi}^-_1(x;\lambda)
= \begin{bmatrix}
\ee^{-\ii\lambda x} u(x;\lambda) \\ \ee^{\ii\lambda x} v(x;\lambda)
\end{bmatrix} .
\label{jost 2}
\end{equation}
Then the equation $\mathscr{L}(q)\boldsymbol{\phi}^-_1 = \lambda\boldsymbol{\phi}^-_1$ will be satisfied provided that
\begin{equation}
\frac{\partial u}{\partial x} (x;\lambda) = \ee^{2\ii\lambda x} q(x)v(x;\lambda)
\quad\text{and}\quad
\frac{\partial v}{\partial x} (x;\lambda) = - \ee^{-2\ii\lambda x} q(x)^*u(x;\lambda) ,
\end{equation}
with
\begin{equation}
u(x;\lambda) \to 1 
\quad\text{and}\quad
v(x;\lambda)\to 0
\quad\text{as }x\to -\infty .
\end{equation}
We recast this as the integral equations
\begin{equation}
u(x;\lambda)
= 1 + \int_{-\infty}^x \ee^{2\ii\lambda y}q(y)v(y;\lambda)\,\dd y
\quad\text{and}\quad
v(x;\lambda)
= - \int_{-\infty}^x \ee^{-2\ii\lambda y}q(y)^*u(y;\lambda)\,\dd y .
\label{u v}
\end{equation}
Substituting the second equation into the first, we arrive at a closed equation for $u$:
\begin{equation}
u(x;\lambda) = 1 - \int_{-\infty}^x K(x,z;\lambda) u(x;\lambda)\,\dd\lambda ,
\quad\text{where}\quad
K(x,z;\lambda) := q(z)^* \int_z^x \ee^{2\ii\lambda(y-z)} q(y)\,\dd y .
\label{u K}
\end{equation}

For fixed $\lambda \in \mathbb{C}_+$, we construct $x\mapsto u(x;\lambda)$ via Neumann iteration in the space $C(\mathbb{R})$ equipped with the supremum norm.  This scheme will converge provided
\begin{equation}
\sup_{x\in\mathbb{R}} \bigg| \int_{-\infty}^x K(x,z;\lambda) u(z;\lambda)\,\dd z \bigg|
< \sup_{z\in\mathbb{R}} |u(z;\lambda)| .
\label{contraction}
\end{equation}
Using Cauchy--Schwarz, we estimate
\begin{equation}
\begin{aligned}
\bigg| \int_{-\infty}^x &K(x,z;\lambda) u(z;\lambda)\,\dd z \bigg|
\leq \int_{-\infty}^x \int_z^x |q(y)||q(z)| \ee^{2\Im(\lambda) (z-y)}\,\dd y\,\dd z \\
&\leq \left( \int_{\mathbb{R}} \int_z^\infty |q(z)|^2 \ee^{2\Im(\lambda) (z-y)}\,\dd y\,\dd z \right)^{\frac{1}{2}} \left( \int_{\mathbb{R}} \int_{-\infty}^y |q(y)|^2 \ee^{2\Im(\lambda) (z-y)}\,\dd z\,\dd y\right)^{\frac{1}{2}} \\
&\leq \frac{\|q\|_{L^2(\mathbb{R})}^2}{2\Im(\lambda)} .
\end{aligned}
\end{equation}
As long as the condition \eqref{beta0} is satisfied, we see that the inequality \eqref{contraction} holds, and so there exists a unique solution $u(x;\lambda)$ to \eqref{u K} in $C(\mathbb{R})$.   A standard bootstrap argument then demonstrates that $u$ is in fact (infinitely) differentiable, and so we may define $v$ via \eqref{u v}.  Returning to \eqref{jost 2}, we obtain the Jost solution $\boldsymbol{\phi}^-_1$, as desired.  Real-analyticity in $q$ then follows immediately from the convergent Neumann series for $u$.
\end{proof}

\begin{corollary}[Perturbation determinants and Wronskians for $L^2(\mathbb{R})$ potentials]\label{p:pert-to-wron}
For any $q\in L^2(\mathbb{R})$ and $\lambda\in\mathbb{C}_+$ satisfying~\eqref{beta0}, the perturbation determinant $\mathfrak{a}(\lambda;q)$ is equal to the Wronskian~\eqref{a-def} of the Jost solutions.
\end{corollary}
\begin{proof}
Fix $q\in L^2(\mathbb{R})$, $\lambda\in\mathbb{C}_+$ satisfying~\eqref{beta0}, and $x\in\mathbb{R}$.  We will demonstrate that
\begin{equation}
\mathfrak{a}(\lambda;q) = \det\!\left(\boldsymbol{\phi}_1^-(x;\lambda,q);\boldsymbol{\phi}_2^+(x;\lambda,q)\right) .
\label{pert-to-a 2}
\end{equation}

Let $\{q_n\}$ be an arbitrary sequence of Schwartz functions that converges to $q$ in $L^2(\mathbb{R})$ (not necessarily the multisolitons \eqref{qk-def}).  As each $q_n$ is Schwartz, we know from Proposition~\ref{p:pert-to-a} that
\begin{equation}
\mathfrak{a}(\lambda;q_n) 
= a(\lambda;q_n) 
= \det\!\left(\boldsymbol{\phi}_1^-(x;\lambda,q_n);\boldsymbol{\phi}_2^+(x;\lambda,q_n)\right)
\quad\text{for any }\lambda\in\mathbb{C}_+ .
\end{equation}
We know that $q\mapsto \boldsymbol{\phi}_1^-(x;\lambda,q)$ and $q\mapsto \boldsymbol{\phi}_2^+(x;\lambda,q)$ are continuous (indeed, real-analytic) functionals on $L^2(\mathbb{R})$ by the previous proposition, and so
\begin{equation}
\lim_{n\to\infty} a(\lambda;q_n) = \det\!\left(\boldsymbol{\phi}_1^-(x;\lambda,q);\boldsymbol{\phi}_2^+(x;\lambda,q)\right) .
\end{equation}
On the other hand, by Proposition~\ref{p:pert-analytic} we know that $q\mapsto \mathfrak{a}(\lambda;q)$ is also continuous on $L^2(\mathbb{R})$, and so
\begin{equation}
\lim_{n\to\infty} \mathfrak{a}(\lambda;q_n) = \mathfrak{a}(\lambda;q) .
\end{equation}
Collecting the previous three equalities, we conclude that \eqref{pert-to-a 2} holds.
\end{proof}

\subsection{Jost solutions associated with the rogue waves of infinite order:  proof of Theorem~\ref{thm:RWIO-Jost}}{\phantom{X}}\newline
\label{s:RWIO-Jost}

From Proposition~\ref{p:jost}, we already know that as an $L^2(\mathbb{R})$ function, the general rogue wave of infinite order $Q(\diamond,t, \mathbf{G}(\pa,\pb), \amp)$ admits one pair of Jost solutions of \eqref{Lax-x} defined uniquely by the normalization conditions \eqref{jost} for $\Im(\lambda) > 4\amp$ (using \eqref{M Q intro} to compute the lower bound).  In general, we do not expect that the Jost solutions exist throughout the upper half-plane for such a potential.  Nevertheless, we will now show that for the potential $x\mapsto Q(x,t,\mathbf{G}(\pa,\pb),\amp)$, the Jost solutions are uniquely defined all the way down to the real axis.
More precisely, for each fixed $t\in\mathbb{R}$, the Zakharov-Shabat/AKNS problem
\begin{equation} 
\mathbf{u}_x(x;\lambda) = \begin{bmatrix} -\ii \lambda & Q(x,t;\mathbf{G}(\pa,\pb),\amp) \\ -Q(x,t;\mathbf{G}(\pa,\pb),\amp)^* & \ii \lambda \end{bmatrix} \mathbf{u}(x;\lambda)
\label{ZS-rwio}
\end{equation}
has solutions $\mathbf{u}=\boldsymbol{\phi}^{-}_1(\lambda;x)$ and $\mathbf{u}=\boldsymbol{\phi}^{+}_2(x;\lambda)$ uniquely determined by the asymptotic behavior \eqref{jost} whenever $\lambda\in\overline{\mathbb{C}_+}\setminus\{ 0\}$, and has solutions $\mathbf{u}=\boldsymbol{\phi}^+_1(\lambda;x)$ and $\mathbf{u}=\boldsymbol{\phi}^-_2(x;\lambda)$ uniquely determined by the asymptotic behavior \eqref{scat-relation} whenever $\lambda\in\overline{\mathbb{C}_-}\setminus\{0\}$.

Instead of attempting to construct these solutions from considering the potential $q=Q(\diamond, t;\mathbf{G}(\pa,\pb),\amp)$ as an $L^2$ perturbation of the zero background $q=0$ and formulating suitable integral equations as in the proof of Proposition~\ref{p:jost}, we rely on the fact that the rogue waves of infinite order have a Riemann-Hilbert problem representation \cite[Riemann-Hilbert Problem 1]{BilmanM2025} stated below, which provides a fundamental solution matrix for \eqref{ZS-rwio}:
\begin{rhp}[Rogue waves of infinite order]
Let $(x,t)\in\mathbb{R}^2$, and fix $\amp>0$ and a matrix $\mathbf{G}=\mathbf{G}(\pa,\pb)$ of the form \eqref{G-mat}. Let $\rho>0$ be arbitrary and fixed\footnote{\cite[Riemann-Hilbert Problem 1]{BilmanM2025} was stated with the jump contour $|\lambda|=1$. However, the jump contour can be taken as any Schwarz-symmetric Jordan curve surrounding the origin, in particular as the circle $|\lambda|=\rho$.}.
 Find a $2\times 2$ matrix $\mathbf{P}(\lambda;x,t,\mathbf{G}(\pa,\pb),\amp)$ with the following properties:
\begin{itemize}
\item[]\textbf{Analyticity:}  $\mathbf{P}(\lambda;x,t,\mathbf{G},\amp)$ is analytic in $\lambda$ for $|\lambda|\neq \rho$, and it takes continuous boundary values on the clockwise-oriented unit circle from the interior and exterior.
\item[]\textbf{Jump condition:} The boundary values\footnote{We use the standard convention that a subscript $+$ (resp., $-$) denotes a boundary value taken on an oriented contour arc from the left (resp., right).} on the circle $|\lambda|=\rho$ are related as follows:
\begin{equation}
\mathbf{P}_+(\lambda;x,t,\mathbf{G},\amp)=\mathbf{P}_-(\lambda;x,t,\mathbf{G},\amp)
\ee^{-\ii(\lambda x+\lambda^2t+2 \amp \lambda^{-1})\sigma_3}\mathbf{G}
\ee^{\ii(\lambda x+\lambda^2t+2\amp \lambda^{-1})\sigma_3},\quad |\lambda|=\rho.
\label{P-jump}
\end{equation}
\item[]\textbf{Normalization:}  $\mathbf{P}(\lambda;x,t,\mathbf{G},\amp)\to\mathbb{I}$ as $\lambda\to\infty$.
\end{itemize}
\label{rhp:near-field}
\end{rhp}
From the (unique) solution of this Riemann-Hilbert problem, one has
\begin{equation}
Q(x,t;\mathbf{G}(\pa,\pb),\amp):= 2\ii \lim_{\lambda\to\infty}\lambda P_{12}(\lambda;x,t,\mathbf{G}(\pa,\pb),\amp).
\label{Psi-def}
\end{equation}
Moreover, a ``dressing'' calculation \cite[Proposition 3]{BilmanLM2020} shows that 
\begin{equation}
\mathbf{U}(\lambda;x,t,\mathbf{G}(\pa,\pb),\amp ) := \mathbf{P}(\lambda;x, t, \mathbf{G}(\pa,\pb),\amp ) \ee^{-\ii (\lambda x + \lambda^2t) \sigma_3},\qquad | \lambda | \neq \rho, 
\label{W-from-P}
\end{equation}
is a fundamental solution matrix\footnote{In fact, the dressing argument provides a fundamental simultaneous solution matrix for the system of Lax pair equations, not only for the equation \eqref{ZS-rwio}.} for \eqref{ZS-rwio}.  Indeed, the linear independence of the columns of $\mathbf{U}$ follows from 
\begin{equation}
\det(\mathbf{U}(\lambda;x,t,\mathbf{G}(\pa,\pb),\amp))=\det(\mathbf{P}(\lambda;x,t,\mathbf{G}(\pa,\pb),\amp))=1.
\label{eq:linearly-independent}
\end{equation}  
Since the radius $\rho>0$ of the jump contour in Riemann-Hilbert Problem~\ref{rhp:near-field} is arbitrary, $\mathbf{U}(\lambda;x,t,\mathbf{G}(\pa,\pb),\amp)$ as written in \eqref{W-from-P} is ambiguous.  To properly define this fundamental solution matrix given $\lambda\in\mathbb{C}\setminus\{0\}$, we assume that $\rho>0$ is chosen so that $0<\rho<|\lambda|$; therefore the matrix function $\lambda\mapsto\mathbf{P}(\lambda;x,t,\mathbf{G}(\pa,\pb),\amp)$ in \eqref{W-from-P} is the restriction of the solution to Riemann-Hilbert Problem~\ref{rhp:near-field} to the unbounded domain exterior to the jump contour.  With this understanding, the Jost solutions for $Q(x,t;\mathbf{G}(\pa,\pb),\amp)$ are defined as follows.
\begin{proposition}[Jost solutions extracted from the Riemann-Hilbert problem]
If $\lambda\in\overline{\mathbb{C}_+}\setminus\{0\}$, then the unique solutions $\mathbf{u}=\boldsymbol{\phi}_1^-(x;\lambda)$ and $\mathbf{u}=\boldsymbol{\phi}_2^+(x;\lambda)$ of \eqref{ZS-rwio} satisfying the normalization conditions \eqref{jost} are given explicitly in terms of the columns of $\mathbf{U}(\lambda;x,t,\mathbf{G}(\pa,\pb),\amp)=\begin{bmatrix}\mathbf{u}^1(\lambda;x,t,\mathbf{G}(\pa,\pb),\amp);& \mathbf{u}^2(\lambda;x,t,\mathbf{G}(\pa,\pb),\amp)\end{bmatrix}$ by
\begin{equation}
\boldsymbol{\phi}_1^-(x;\lambda):=\ee^{-4\ii\amp\lambda^{-1}}\ee^{\ii\lambda^2 t}\mathbf{u}^1(\lambda;x,t,\mathbf{G}(\pa,\pb),\amp),
\label{eq:Jost-minus-1}
\end{equation}
\begin{equation}
\boldsymbol{\phi}_2^+(x;\lambda):=\ee^{-\ii\lambda^2 t}\mathbf{u}^2(\lambda;x,t,\mathbf{G}(\pa,\pb),\amp).
\label{eq:Jost-plus-2}
\end{equation}
Likewise, if $\lambda\in\overline{\mathbb{C}_-}\setminus\{0\}$, the unique solutions $\mathbf{u}=\boldsymbol{\phi}_1^+(x;\lambda)$ and $\mathbf{u}=\boldsymbol{\phi}_2^-(x;\lambda)$ of \eqref{ZS-rwio} satisfying the normalization conditions \eqref{scat-relation} are
\begin{equation}
\boldsymbol{\phi}_1^+(x;\lambda):=\ee^{\ii\lambda^2t}\mathbf{u}^1(\lambda;x,t,\mathbf{G}(\pa,\pb),\amp),
\label{eq:Jost-plus-1}
\end{equation}
\begin{equation}
\boldsymbol{\phi}_2^-(x;\lambda):=\ee^{4\ii\amp\lambda^{-1}}\ee^{-\ii\lambda^2 t}\mathbf{u}^2(\lambda;x,t,\mathbf{G}(\pa,\pb),\amp).
\label{eq:Jost-minus-2}
\end{equation}
\label{prop:Jost-defs}
\end{proposition}
\begin{proof}
Note that the definitions in \eqref{eq:Jost-minus-1}--\eqref{eq:Jost-plus-2} make sense for all $\lambda\neq 0$, not just for those also in $\overline{\mathbb{C}_+}$; likewise the definitions in \eqref{eq:Jost-plus-1}--\eqref{eq:Jost-minus-2} make sense for all $\lambda\neq 0$, not just for those also in $\overline{\mathbb{C}_-}$.  Moreover, the dressing argument shows that all four functions defined for arbitrary $\lambda\neq 0$ are all solutions of the first-order system \eqref{ZS-rwio}.  We first prove that for $\lambda\neq 0$ fixed, all four solutions satisfy the corresponding normalization conditions \eqref{jost}--\eqref{scat-relation}.  Then we prove that if also $\mathrm{Im}(\lambda)\ge 0$, the solutions \eqref{eq:Jost-minus-1}--\eqref{eq:Jost-plus-2} are the only ones satisfying \eqref{jost} while if $\mathrm{Im}(\lambda)\le 0$, the solutions \eqref{eq:Jost-plus-1}--\eqref{eq:Jost-minus-2} are the only ones satisfying \eqref{scat-relation}.

Our approach makes use of the asymptotic analysis performed in \cite[Section 2]{BilmanM2025} in the limit $x\to+\infty$ for values of $v:=t x^{-\frac{3}{2}}$ lying in compact subsets of $(-54^{-\frac{1}{2}}, 54^{-\frac{1}{2}})$.  That analysis assumes that $\amp = 1$ and that $A,B>0$ with $A^2+B^2=1$.  We proceed here under the same assumptions and later show how to remove these restrictions.

According to \cite[Section 2]{BilmanM2025}, we have
\begin{multline}
\mathbf{P}(\lambda;x,t,\mathbf{G}(\pa,\pb),\amp=1) = \mathbf{F}(x^{\frac{1}{2}}\lambda;x,v,\mathbf{G}(\pa,\pb) ) \left( \frac{x^{\frac{1}{2}}\lambda - z_1(v)}{x^{\frac{1}{2}}\lambda - z_2(v)} \right)^{\ii p \sigma_3}, \\
 p:=\frac{1}{2\pi}\ln\!\left(1+\frac{\pb^2}{\pa^2}\right),
\label{P-F-relation}
\end{multline}
where $z_1(v)<0<z_2(v)$ are the critical points nearest the origin of the function $z\mapsto\vartheta(z;v):=z+vz^2+2z^{-1}$, and where the $2\times 2$ matrix-valued function $\mathbf{F}(z;x,v,\mathbf{G}(\pa,\pb) )$ satisfies a small-norm Riemann-Hilbert problem: $z\mapsto\mathbf{F}(z;x,v,\mathbf{G}(\pa,\pb) )$ is analytic for $z$ in the complement of a compact jump contour $\Sigma_{\mathbf{F}}$ of finite total arc length with a jump matrix $\mathbf{V}^{\mathbf{F}}(z;x,v,\mathbf{G}(\pa,\pb))$ that satisfies:
\begin{equation}
\left\|\mathbf{V}^\mathbf{F}(\diamond;x,v,\mathbf{G}(\pa,\pb))-\mathbb{I}\right\|_{L^\infty(\Sigma_\mathbf{F})}=O(x^{-\frac{1}{4}}),\quad x\to+\infty,
\label{eq:VF-estimate}
\end{equation}
together with the normalization $\mathbf{F}(z;x,v,\mathbf{G}(\pa,\pb) ) \to \mathbb{I}$ as $z\to\infty$. Then standard small-norm theory implies the $L^2$ estimate 
\begin{equation}
\| \mathbf{F}_-(\diamond; x, v,\mathbf{G}(\pa,\pb)) - \mathbb{I} \|_{L^2(\Sigma_{\mathbf{F}})}=O(x^{-\frac{1}{4}}), \quad x\to+\infty,
\label{F-basic-L2}
\end{equation} 
see \cite[Equation (2.41)]{BilmanM2025}. 

\begin{remark}
The contour $\Sigma_{\mathbf{F}}$ in \cite{BilmanM2025} depends on the two critical points $z_1(v)$ and $z_2(v)$.  Nevertheless, in the case of interest here, $\Sigma_{\mathbf{F}}$ can be chosen independently of $v$.  Indeed, in the limit $x\to +\infty$ with $t\in\mathbb{R}$ fixed, we have $v = tx^{-\frac32} \to 0$ and
\begin{equation}
z_1(v) = - \sqrt{2} + O(x^{-\frac32})
\quad\text{and}\quad
z_2(v) = \sqrt{2} + O(x^{-\frac32}) .
\label{z1 z2}
\end{equation}
Consequently, we may choose $\Sigma_{\mathbf{F}}$ for $v=0$ as described in \cite{BilmanM2025}, and the same contour works for all $x>0$ sufficiently large given $t\in\mathbb{R}$ since $z_1(v)$ and $z_2(v)$ remain in a compact subset of $\mathbb{C} \setminus \Sigma_{\mathbf{F}}$.
\end{remark}

Making use of the Cauchy transform representation
\begin{multline}
\mathbf{F}(z; x, v , \mathbf{G}(\pa,\pb)) = \mathbb{I} + \frac{1}{2\pi \ii} \int_{\Sigma_{\mathbf{F}}} \frac{\mathbf{F}_-(w; x, v, \mathbf{G}(\pa,\pb))\left( \mathbf{V}^{\mathbf{F}}(w; x, v, \mathbf{G}(\pa,\pb)) - \mathbb{I} \right)}{ w - z}\,\dd w, \\
z \in\mathbb{C}\setminus \Sigma_{\mathbf{F}},
\label{F-Plemelj}
\end{multline}
shows that
\begin{multline}
\|\mathbf{F}(x^{\frac{1}{2}}\lambda;x,v,\mathbf{G}(\pa,\pb))-\mathbb{I}\|\le\delta\int_{\Sigma_\mathbf{F}}\|\mathbf{V}^\mathbf{F}(w;x,v,\mathbf{G}(\pa,\pb))-\mathbb{I}\|\,|\dd w|
\\
+\delta\int_{\Sigma_\mathbf{F}}\|\mathbf{F}_-(w;x,v,\mathbf{G}(\pa,\pb))-\mathbb{I}\|\,\|\mathbf{V}^\mathbf{F}(w;x,v,\mathbf{G}(\pa,\pb))-\mathbb{I}\|\,|\dd w|,
\label{eq:F-I-pre-integration}
\end{multline}
where $\|\cdot\|$ denotes a matrix norm induced from an arbitrary norm on $\mathbb{C}^2$ and 
\begin{equation}
\delta:=\frac{1}{2\pi}\sup_{w\in\Sigma_\mathbf{F}}|w-x^\frac{1}{2}\lambda|^{-1}=O(x^{-\frac{1}{2}}),\quad x\to+\infty
\end{equation}
because $\lambda\neq 0$ and $\Sigma_\mathbf{F}$ are independent of $x>0$.  Since the estimate \eqref{eq:VF-estimate} implies both a $L^1(\Sigma_\mathbf{F})$ and a $L^2(\Sigma_\mathbf{F})$ estimate of the same order, it follows from \eqref{F-basic-L2} and Cauchy-Schwarz that
\begin{equation}
\mathbf{F}(x^{\frac{1}{2}}\lambda;x,v,\mathbf{G}(\pa,\pb))=\mathbb{I}+O(x^{-\frac{3}{4}}),\quad x\to+\infty,
\label{eq:F-at-moving-point}
\end{equation}
with the dominant term in the estimate being the first one on the right-hand side of \eqref{eq:F-I-pre-integration}.
Similarly, we may expand the explicit term in \eqref{P-F-relation} using also \eqref{z1 z2} and obtain:
\begin{equation}
\begin{aligned}
\left(\frac{x^\frac{1}{2}\lambda-z_1(v)}{x^\frac{1}{2}\lambda-z_2(v)}\right)^{\ii p\sigma_3} &= \mathbb{I} + \frac{(z_2(v)-z_1(v))\,\ii p}{x^\frac{1}{2}\lambda}\sigma_3 + O(x^{-1}) \\ & =\mathbb{I} + \frac{2\sqrt{2}\,\ii p}{x^\frac{1}{2}\lambda}\sigma_3 + O(x^{-1}),\quad x\to +\infty.
\end{aligned}
\label{eq:outer-at-moving-point}
\end{equation}
Using \eqref{eq:F-at-moving-point} and \eqref{eq:outer-at-moving-point} in \eqref{P-F-relation} gives
\begin{equation}
\mathbf{P}(\lambda;x,t,\mathbf{G}(\pa,\pb),\amp=1)
=\mathbb{I} + \frac{2\sqrt{2}\,\ii p}{x^\frac{1}{2}\lambda}\sigma_3 + O(x^{-\frac{3}{4}}),\quad x\to +\infty.
\label{P-F-fixed-zeta-amp-1}
\end{equation}
Although it is not important here, with further effort it is possible to show that the error term $O(x^{-\frac{3}{4}})$ can be sharpened to $O(x^{-1})$ for the diagonal elements (only).

Now we return to the question of how to remove the restrictions that $\amp=1$ and $A,B>0$ with $A^2+B^2=1$.  First we extend the asymptotic result \eqref{P-F-fixed-zeta-amp-1} from $\amp=1$ to an arbitrary fixed $\amp>0$. 
By the scaling symmetry\footnote{Under the scaling used in \eqref{P-fixed-zeta-general-amp}, the jump circle is mapped to the circle of radius $\rho\amp^{-1}$, and the condition $\rho<|\lambda|$ becomes $\rho\amp^{-1}<|\lambda|\amp^{-1}$. So, we readjust the value of $\rho$ accordingly.} proved in \cite[Proposition 1.2 and Appendix A]{BilmanM2025}, 
\begin{equation}
\begin{aligned}
\mathbf{P}(\lambda;x,t,\mathbf{G}(\pa,\pb),\amp) &= \mathbf{P}(\lambda\amp^{-1}; \amp x, \amp^2 t,\mathbf{G}(\pa,\pb),1) \\ &= \mathbb{I} + \frac{2\sqrt{2\amp}\,\ii p}{x^{\frac{1}{2}}\lambda}\sigma_3 + O(x^{-\frac{3}{4}}),\quad x\to+\infty.
\end{aligned}
\label{P-fixed-zeta-general-amp}
\end{equation}
Next we remove the restriction on $A,B$ by noting that, according to the conditions of Riemann-Hilbert Problem~\ref{rhp:near-field}, 
\begin{equation}
\mathbf{P}(\lambda;x,t,\mathbf{G}(\widetilde{A},\widetilde{B}),\amp)=\begin{cases}
\ee^{\ii\arg(AB)\sigma_3/2}\mathbf{P}(\lambda;x,t,\mathbf{G}(A,B),\amp)\ee^{-\ii\arg(AB)\sigma_3/2},&|\lambda|>\rho,\\
\ee^{\ii\arg(AB)\sigma_3/2}\mathbf{P}(\lambda;x,t,\mathbf{G}(A,B),\amp)\ee^{\ii \arg(A/B)\sigma_3/2},&|\lambda|<\rho,\end{cases}
\end{equation}
wherein the normalized parameters
\begin{equation}
\widetilde{A}:=\frac{|A|}{\sqrt{|A|^2+|B|^2}}\quad\text{and}\quad \widetilde{B}:=\frac{|B|}{\sqrt{|A|^2+|B|^2}}
\end{equation}
satisfy the conditions $\widetilde{A},\widetilde{B}>0$ and $\widetilde{A}^2+\widetilde{B}^2=1$.  Since given fixed $\lambda$, the radius $\rho>0$ was chosen so that $|\lambda|>\rho$, we conjugate \eqref{P-fixed-zeta-general-amp} by a unit-determinant diagonal matrix to generalize the result and obtain the same asymptotic formula with 
\begin{equation}
p=\frac{1}{2\pi}\ln\left(1+\frac{\widetilde{B}^2}{\widetilde{A}^2}\right)=\frac{1}{2\pi}\ln\left(1+\left|\frac{B}{A}\right|^2\right)
\label{eq:p-normalized}
\end{equation}
as recorded in \eqref{eq:p-pbar} and with the off-diagonal elements of the error matrix modified by constant factors that do not change the form of their $O(x^{-\frac{3}{4}})$ estimates.  It then follows from \eqref{eq:Jost-plus-2} and \eqref{eq:Jost-plus-1} and the definition \eqref{W-from-P} that for all $\lambda\neq 0$, the solution $\mathbf{u}=\boldsymbol{\phi}_2^+(x;\lambda)$ of \eqref{ZS-rwio} satisfies
the refined normalization condition \eqref{eq:refined-Jost-plus-2}, while the solution $\mathbf{u}=\boldsymbol{\phi}_1^+(x;\lambda)$ satisfies the refined normalization condition \eqref{eq:refined-Jost-plus-1}.

To get asymptotics in the opposite direction $x\to -\infty$, we combine the scaling symmetry in \eqref{P-fixed-zeta-general-amp} with \cite[Proposition A.1 and Equation (A.3)]{BilmanM2025}.
For $x<0$ and $y:=-x>0$, this gives
\begin{equation}
\mathbf{P}(\lambda; - y, t,\mathbf{G}(\pa,\pb),\amp)  = \sigma_3 \mathbf{P}(-\lambda; y, t,\mathbf{G}(\pb,\pa),\amp) \ee^{4\ii \amp \lambda^{-1}\sigma_3}\sigma_3 .
\label{P-sym}
\end{equation}
Since $y\to+\infty$ as $x\to-\infty$, we use the asymptotic formula \eqref{P-fixed-zeta-general-amp} on the right-hand side of \eqref{P-sym}.  Since we have to swap the parameters $\pa,\pb$ we therefore obtain
\begin{equation}
\mathbf{P}(\lambda;x,t,\mathbf{G}(\pa,\pb),\amp)=\left(\mathbb{I} - \frac{2\sqrt{2\amp}\,\ii\bar{p}}{|x|^{\frac{1}{2}}\lambda}\sigma_3 + O(|x|^{-\frac{3}{4}})\right)\ee^{4\ii\amp\lambda^{-1}\sigma_3},\quad x\to -\infty,
\end{equation}
where $\bar{p}$ is defined as in \eqref{eq:p-pbar} (swapping $\pa,\pb$ in $p$).
It then follows from \eqref{eq:Jost-minus-1} and \eqref{eq:Jost-minus-2} and the definition \eqref{W-from-P} that for all $\lambda\neq 0$, the solution $\mathbf{u}=\boldsymbol{\phi}_1^-(x;\lambda)$ of \eqref{ZS-rwio} satisfies the refined normalization condition \eqref{eq:refined-Jost-minus-1}, while the solution $\mathbf{u}=\boldsymbol{\phi}_2^-(x;\lambda)$ satisfies the refined normalization condition \eqref{eq:refined-Jost-minus-2}.

To complete the proof of Proposition~\ref{prop:Jost-defs}, it remains to establish the uniqueness of the determination of the solutions $\boldsymbol{\phi}_1^-(x;\lambda)$ and $\boldsymbol{\phi}_2^+(x;\lambda)$ from the asymptotic conditions \eqref{jost} when the condition $\mathrm{Im}(\lambda)\ge 0$ is also included.  For this, we note that according to \eqref{eq:linearly-independent}, the solutions $\boldsymbol{\phi}_1^\pm(x;\lambda)$ form a fundamental pair for $\lambda\in\overline{\mathbb{C}_+}\setminus\{0\}$.  Adding to $\boldsymbol{\phi}_1^-(x;\lambda)$ an arbitrary multiple of $\boldsymbol{\phi}_2^-(x;\lambda)$ we find that for fixed $\lambda\neq 0$,
\begin{equation}
\ee^{\ii\lambda x}\left[\boldsymbol{\phi}_1^-(x;\lambda)+c\boldsymbol{\phi}_2^-(x;\lambda)\right] = \begin{bmatrix}1\\0\end{bmatrix}+o(1) + c\ee^{2\ii\lambda x}\left(\begin{bmatrix}0\\1\end{bmatrix} + o(1)\right),\quad x\to -\infty
\end{equation}
where we used \eqref{eq:refined-Jost-minus-1} and \eqref{eq:refined-Jost-minus-2}.  Clearly, there is no limiting value at all for $\mathrm{Im}(\lambda)\ge 0$ unless $c=0$.  Similarly the solutions $\boldsymbol{\phi}_1^+(x;\lambda)$ and $\boldsymbol{\phi}_2^+(x;\lambda)$ form a fundamental pair for all $\lambda \neq 0$, and
\begin{equation}
\ee^{-\ii\lambda x}\left[\boldsymbol{\phi}_2^+(x;\lambda) + c\boldsymbol{\phi}_1^+(x;\lambda)\right] = \begin{bmatrix}0\\1\end{bmatrix}+o(1) + c\ee^{2\ii\lambda x}\left(\begin{bmatrix}1\\0\end{bmatrix}+o(1)\right),\quad x\to +\infty
\end{equation}
using \eqref{eq:refined-Jost-plus-2} and \eqref{eq:refined-Jost-plus-1}.  Again if $\mathrm{Im}(\lambda)\ge 0$ there is no limit at all unless $c=0$.  The unique determination of solutions $\mathbf{u}=\boldsymbol{\phi}_1^+(x;\lambda)$ and $\mathbf{u}=\boldsymbol{\phi}_2^-(x;\lambda)$ from the normalization condition \eqref{scat-relation} provided that also $\mathrm{Im}(\lambda)\le 0$ is shown similarly.  This finishes the proof of Proposition~\ref{prop:Jost-defs}.
\end{proof}

So far, we have shown statement \ref{it:RWIO-Jost-i} of Theorem~\ref{thm:RWIO-Jost}.  Statement \ref{it:RWIO-Jost-ii} follows from the analyticity of $\lambda\mapsto \mathbf{P}(\lambda;x,t,\mathbf{G}(\pa,\pb),\amp)$ in the domain $|\lambda|>\rho$ asserted in Riemann-Hilbert Problem~\ref{rhp:near-field}, and by comparing the definitions \eqref{eq:Jost-minus-1}--\eqref{eq:Jost-minus-2}.  Finally, statement \ref{it:RWIO-Jost-iii} follows immediately from the definitions  \eqref{eq:Jost-minus-1}--\eqref{eq:Jost-plus-2}, the unit-determinant relation \eqref{eq:linearly-independent}, and the formula \eqref{a Q} from Theorem~\ref{thm:a Q}.  This completes the proof of Theorem~\ref{thm:RWIO-Jost}.

 \end{document}